\documentclass[11pt,a4paper]{article}
\usepackage[T1]{fontenc}
\usepackage[utf8]{inputenc}
\usepackage{lmodern}
\usepackage[margin=28mm]{geometry}
\usepackage{amsmath,amssymb,amsthm,mathtools}
\usepackage{microtype}
\usepackage{enumitem}
\usepackage{xcolor}
\usepackage{hyperref}
\hypersetup{colorlinks=true,linkcolor=blue!45!black,citecolor=blue!45!black,urlcolor=blue!45!black,
  pdftitle={Sharp Power Concavity for Fractional Torsion and Poisson Problems in Bounded Convex Domains},
  pdfsubject={Version 30, 10 December 2026}, pdfauthor={Yumeng Liu, Shujun Shi, Yuzhou Zhang}}
\usepackage{aliascnt}
\usepackage[capitalise,nameinlink,noabbrev]{cleveref}
\numberwithin{equation}{section}
\newtheorem{theorem}{Theorem}[section]
\newaliascnt{proposition}{theorem}
\newtheorem{proposition}[proposition]{Proposition}
\aliascntresetthe{proposition}
\crefname{proposition}{Proposition}{Propositions}
\newaliascnt{lemma}{theorem}
\newtheorem{lemma}[lemma]{Lemma}
\aliascntresetthe{lemma}
\crefname{lemma}{Lemma}{Lemmas}
\newaliascnt{corollary}{theorem}
\newtheorem{corollary}[corollary]{Corollary}
\aliascntresetthe{corollary}
\crefname{corollary}{Corollary}{Corollaries}
\theoremstyle{definition}
\newaliascnt{definition}{theorem}

\aliascntresetthe{definition}
\crefname{definition}{Definition}{Definitions}
\theoremstyle{remark}
\newaliascnt{remark}{theorem}
\newtheorem{remark}[remark]{Remark}
\aliascntresetthe{remark}
\crefname{remark}{Remark}{Remarks}
\newcommand{\R}{\mathbb R}
\newcommand{\Sph}{\mathbb S}
\newcommand{\dd}{\,\mathrm d}
\newcommand{\dist}{\operatorname{dist}}
\newcommand{\diam}{\operatorname{diam}}
\newcommand{\supp}{\operatorname{supp}}

\newcommand{\PV}{\operatorname{PV}}
\newcommand{\E}{\mathcal E}
\newcommand{\V}{\mathcal V}

\DeclareMathOperator{\Op}{Op}
\setlist[enumerate]{leftmargin=*,itemsep=3pt,topsep=5pt}
\allowdisplaybreaks[1]

\newcommand{\Id}{\mathrm{Id}}
\newcommand{\pa}{p_\alpha}
\newcommand{\EE}{\mathbb E}

\title{\textbf{Sharp Power Concavity for Fractional Torsion and Poisson Problems in Bounded Convex Domains}}
\author{\textbf{Yumeng Liu}\and \textbf{Shujun Shi}\thanks{Corresponding author} \and \textbf{Yuzhou Zhang}}
\date{}

\newcommand{\printauthorinformation}{%
	\par\bigskip
	\begingroup
	\small
	\setlength{\parindent}{0pt}%
	
	\noindent
	\textbf{Yumeng Liu}\par
	School of Mathematical Sciences, Harbin Normal University, Harbin 150025, Heilongjiang Province, China.\par
	\textit{Email:}
	\href{mailto:2026400065@stu.hrbnu.edu.cn}{2026400065@stu.hrbnu.edu.cn}.
	
	\par\medskip
	
	\noindent
	\textbf{Shujun Shi}\par
		School of Mathematical Sciences, Harbin Normal University, Harbin 150025, Heilongjiang Province, China.\par
	\textit{Email:}
	\href{mailto:shjshi@hrbnu.edu.cn}{shjshi@hrbnu.edu.cn}.
	
	\par\medskip
	
	\noindent
	\textbf{Yuzhou Zhang}\par
		School of Mathematical Sciences, Harbin Normal University, Harbin 150025, Heilongjiang Province, China.\par
	\textit{Email:}
	\href{mailto:yuzhouzhang@stu.hrbnu.edu.cn}{yuzhouzhang@stu.hrbnu.edu.cn}.
		
	\endgroup
}

\begin{document}
\maketitle
\begin{abstract}
Let $\Omega\subset\mathbb R^n$, $n\ge2$, be a bounded convex domain, and let
$0<\alpha<2$. We prove that the zero-exterior torsion function $u$ for
$(-\Delta)^{\alpha/2}$ satisfies $D^2(u^{1/\alpha})<0$ in $\Omega$.
This proves both parts of Kulczycki's conjecture and, for \(0<\alpha<1\), strengthens the conjectured concavity of \(u\) to \(1/\alpha\)-concavity. For the Poisson equation with positive
right-hand side $f$, we prove that $u^{q/(1+\alpha q)}$ is concave
whenever $1\le q<\infty$ and $f^q$ is concave.   If \(f\) is smooth in \(\Omega\), then \(D^2(u^{q/(1+\alpha q)})\) is negative definite throughout \(\Omega\). Thin convex domains show that both
powers are optimal, even among smooth uniformly convex domains.
For all sufficiently small positive $q$, log-concavity of the solution
can fail on a ball with smooth positive $q$-concave data.

\end{abstract}

\noindent\textbf{Keywords.} Fractional Laplacian; torsion function;
power concavity; Poisson equation; convex domain; stable process.

\medskip
\noindent\textbf{2020 Mathematics Subject Classification.}
Primary 35R11; Secondary 35B50, 26B25, 35J05.

\section{Introduction}\label{sec:introduction}

Throughout the paper, a domain is a nonempty connected open set.
For a bounded domain $\Omega\subset\R^n$ and $0<\alpha<2$, consider
\begin{equation}\label{eq:problem}
 \begin{cases}
 P_\alpha u:=(-\Delta)^{\alpha/2}u=1&\text{in }\Omega,\\
 u=0&\text{in }\R^n\setminus \Omega.
 \end{cases}
\end{equation}
Here $P_\alpha$ denotes the fractional Laplacian on $\R^n$ with Fourier
symbol $|\xi|^\alpha$. We denote the unique weak solution of
\eqref{eq:problem} by $u_{\alpha,\Omega}$ and call it the fractional torsion
function of $\Omega$. For bounded convex domains,
$u_{\alpha,\Omega}(x)$ is also the expected exit time from $\Omega$ of the
isotropic $\alpha$-stable process started at $x$, with characteristic
exponent $|\xi|^\alpha$; see \cite{Getoor,BogdanEtAl}.
We write $Df$ and $D^2f$ for the gradient and Hessian, and
$f_e=Df\cdot e$, $f_{ee}=D^2f[e,e]$ for directional derivatives.
For symmetric matrices, inequalities are in the sense of quadratic forms;
$A<0$ means negative definiteness. The identity matrix is $\Id$,
and $\Sph^{n-1}$ denotes the unit sphere in $\R^n$.

For $p>0$, a positive function is called \emph{$p$-concave} if its
$p$th power is concave. For the solution of the classical torsion problem
\[
 -\Delta v=1\quad\text{in }\Omega,\qquad v=0\quad\text{on }\partial\Omega,
\]
the square root $v^{1/2}$ is concave on every bounded convex domain.
Makar-Limanov \cite{MakarLimanov} proved this in the plane, and
Borell \cite{Borell} and Kennington \cite{Kennington} proved it in
arbitrary dimension. For the first Dirichlet eigenfunction on a convex
domain, Brascamp and Lieb \cite{BrascampLieb} proved log-concavity.

Kulczycki \cite{Kulczycki} proved concavity of $u_{1,\Omega}$ in bounded
convex planar domains and formulated the following conjecture in
every dimension $n\geq2$:
\[
 \begin{array}{ll}
  u_{\alpha,\Omega}^{1/\alpha}\ \text{is concave},&1<\alpha<2,
       \qquad\text{\cite[Conjecture 7.2(a)]{Kulczycki}},\\[2pt]
  u_{\alpha,\Omega}\ \text{is concave},&0<\alpha<1,
       \qquad\text{\cite[Conjecture 7.2(b)]{Kulczycki}}.
 \end{array}
\]
For \(1<\alpha<2\), Kulczycki [28, Remark 7.3] showed that the universal concavity exponent cannot exceed \(1/\alpha\). His estimate near the vertex of a narrow cone [28, Eq. (71)] yields the same upper bound for \(0<\alpha\leq1\).
Li and Shi \cite{LiShi} subsequently proved that $D^2u_{1,\Omega}$ is
negative definite on every bounded convex domain in arbitrary
dimension. Their proof uses a reflected harmonic extension, together
with superharmonicity of the logarithmic Hessian determinant and
the zero-set theorem of Gleason and Wolff \cite{GleasonWolff}.

For an ellipsoid $E=\{x\in\R^n:x^TAx<1\}$, with $A$ symmetric and
positive definite, the formula of Abatangelo, Jarohs and Salda\~na
\cite[Theorem~1.1]{AbatangeloJarohsSaldana} gives
\mbox{$u_{\alpha,E}(x)=C_{\alpha,E}(1-x^TAx)^{\alpha/2}$} in $E$.
In particular, $D^2(u_{\alpha,E}^{1/\alpha})<0$ in $E$.

For classical elliptic equations, maximum principles for convexity
and constant-rank theorems for the Hessian provide two approaches to
these questions \cite{Korevaar,CaffarelliSpruck,CaffarelliFriedman,
KorevaarLewis,CaffarelliGuanMa,BianGuan}. Curvature estimates for
level sets were obtained in \cite{MaOuZhang,MaZhang}. For the classical torsion function, Jia, Ma and Shi
\cite{JiaMaShiTorsion} used a superharmonic function associated with
$D^2(-\sqrt{u})$ to obtain a convexity estimate. Related estimates
for the Green function and the first eigenfunction appear in
\cite{JiaMaShiGreen}. In the fractional problem the
zero exterior values enter the operator at every interior point
\cite{DiNezzaEtAl,CaffarelliSilvestre}. For concavity and related
properties of fractional eigenfunctions see
\cite{BanuelosKulczyckiMendez,BanuelosDeBlassie,AbatangeloJarohs,DeNittiFernandezReal}.

We write $p_\alpha=1/\alpha$ for $0<\alpha\le2$, and denote by
$u_{2,\Omega}$ the classical Dirichlet torsion function.

For $0<\alpha<2$, we take the weak solution in
$\V_{\alpha/2}(\Omega)=\{v\in H^{\alpha/2}(\R^n):v=0
\text{ a.e.\ on }\R^n\setminus \Omega\}$, with the energy $\E_\alpha(v,w)$ in \eqref{eq:energy}.

\begin{theorem}[Sharp torsion power]\label{thm:main}
Let $n\ge2$, $\Omega\subset\R^n$ be a bounded convex domain, and
$0<\alpha<2$. The solution $u_{\alpha,\Omega}$ of \eqref{eq:problem} is positive
in $\Omega$, belongs to $C^\infty(\Omega)\cap C(\R^n)$, and satisfies
\begin{equation}\label{eq:main-hessian}
 D^2(u_{\alpha,\Omega}^{1/\alpha})(x)<0,\quad x\in \Omega.
\end{equation}
For every $p>1/\alpha$ there is a bounded smooth uniformly convex
domain in $\R^n$ on which $u_{\alpha,\Omega}^p$ fails to be concave.
\end{theorem}

For $0<\alpha<1$ the power in \eqref{eq:main-hessian} exceeds one.
Composing it with $t\mapsto t^\alpha$ gives $D^2u_{\alpha,\Omega}<0$.
For instance, at order $\alpha=1/2$ the Hessian of $u_{\alpha,\Omega}^2$ is
negative definite. At every order in the theorem, with $u=u_{\alpha,\Omega}$,
the equivalent matrix inequality is
\begin{equation}\label{eq:matrix-power}
 uD^2u-\frac{\alpha-1}{\alpha}Du\otimes Du<0.
\end{equation}

We next prescribe the right-hand side. Call $u$ the zero-exterior energy
solution of
\begin{equation}\label{eq:poisson}
 P_\alpha u=f\ \text{in }\Omega,\qquad u=0\ \text{in }\R^n\setminus \Omega,
\end{equation}
if $u\in\V_{\alpha/2}(\Omega)$ and $\E_\alpha(u,z)=\int_{\Omega}fz\dd x$ for
each $z$ in this space. Concavity of a power will refer to the chord
inequality for its continuous representative.

\begin{theorem}[Sharp Poisson power]\label{thm:poisson}
Let $n\ge2$, $\Omega\subset\R^n$ be a bounded convex domain, and fix
$0<\alpha<2$, $1\le q<\infty$. Suppose that $f>0$ on $\Omega$ and $f^q$
is concave there. Then the solution of \eqref{eq:poisson} is positive in
$\Omega$, has a continuous zero extension, and $u^{p_{\alpha,q}}$ is concave, where
\begin{equation}\label{eq:poisson-power}
 p_{\alpha,q}=\frac{q}{1+\alpha q}.
\end{equation}
If $f\in C^\infty(\Omega)$, then $D^2(u^{p_{\alpha,q}})(x)<0$ for every $x\in \Omega$.
For every $p>p_{\alpha,q}$ there are a bounded smooth uniformly convex
domain $\Omega\subset\R^n$ and $f\in C^\infty(\overline{\Omega})$, positive on
$\overline{\Omega}$ with $f^q$ concave, for which $u^p$ fails to be concave.
\end{theorem}

At $\alpha=2$ formula \eqref{eq:poisson-power} gives Kennington's
classical Poisson exponent \cite[Theorems~4.1 and~6.2]{Kennington}.
For finite $q$, the datum is automatically bounded: a supporting affine
function to $f^q$ at any interior point gives an upper bound on $\Omega$.
Thus the concavity assertion requires only positivity and concavity
of $f^q$ in the domain. Kitano \cite[Section~6]{Kitano}
asks for conditions on the forcing that yield power concavity for the fractional Poisson equation. For each $1\le q<\infty$,
\cref{thm:poisson} gives the optimal exponent $q/(1+\alpha q)$ for
positive $f$ such that $f^q$ is concave.

We call $\Omega$ smooth and uniformly convex if its boundary is $C^\infty$
and the outward principal curvatures have a positive lower bound. Our sign
convention is $\mathrm{II}(T,T)=\langle D_T\nu_{\rm out},T\rangle$.
For a fixed smooth uniformly convex domain, we also obtain estimates uniform
on compact intervals of orders.

\begin{theorem}[Fixed-domain estimates and stability]\label{thm:stability}
Let $n\geq2$ and $\Omega\subset\R^n$ be a bounded smooth and uniformly
convex domain. For $0<\alpha<2$, let
$u_{\alpha,\Omega}\in\V_{\alpha/2}(\Omega)$ be the unique weak solution
of \eqref{eq:problem}; at $\alpha=2$, let $u_{2,\Omega}$ solve the
classical zero-Dirichlet torsion problem. For every compact interval
$I\subset(0,2]$ there is $c_{\Omega,I}>0$ such that
\begin{equation}\label{eq:global-power-gap}
 -D^2(u_{\alpha,\Omega}^{\pa})(x)\geq c_{\Omega,I}\Id
 ,\quad x\in \Omega,\ \alpha\in I.
\end{equation}
There also exists $\varepsilon_{\Omega}\in(0,1)$ such that
$D^2u_{\alpha,\Omega}<0$ throughout $\Omega$ whenever
$0<\alpha<1+\varepsilon_{\Omega}$. For each compact interval
$I\Subset(0,1+\varepsilon_{\Omega})$ there exists $c_{\Omega,I}>0$ such that
\[
 D^2u_{\alpha,\Omega}(x)\leq-c_{\Omega,I}\Id,
 \quad x\in \Omega,\ \alpha\in I.
\]
\end{theorem}

The proofs of the two main results use the same weighted integral identity.
Let $v=u^{1/m}$, and suppose that $v$ is concave and $v_{ee}(x_0)=0$
at an interior point. On the chord through $x_0$ in the direction $e$,
$v$ is positive in the interior and vanishes at both endpoints.
Hence $v_{ee}<0$ somewhere on the chord. When we apply
\eqref{eq:main-identity} on the sets $\{v>t\}$, a fixed neighborhood of
that point gives a positive lower bound for the curvature integral
for all sufficiently small $t>0$. For torsion, $m=\alpha$ and $f=1$,
so the left-hand side tends to zero as $t\downarrow0$. For the Poisson
problem, $m=\alpha+1/q$, and the concavity of $f^q$ makes the limit
nonpositive.
This excludes a null direction in both cases.

The rest of the paper is organized as follows.
Section~\ref{sec:preliminaries} gives the weak formulation and a
boundary estimate on bounded convex domains. In
Sections~\ref{sec:identity} and~\ref{sec:nondegeneracy} we derive the
weighted identity and use it to exclude null directions. In
Section~\ref{sec:continuation} we prove concavity of the sharp torsion
power on smooth uniformly convex domains by continuation from
$\alpha=2$. In Section~\ref{sec:general} we pass to general bounded
convex domains by exhaustion and prove the fixed-domain estimates.
Section~\ref{sec:poisson-proof} treats the Poisson problem by varying
the right-hand side from $1$ to $f$. In Section~\ref{sec:examples} we
use the same family of thin convex frusta to prove sharpness for both
the torsion problem and the Poisson problem with nonconstant
right-hand side. On the unit ball we also construct a smooth positive $f$ such that $f^q$ is
concave for all sufficiently small $q>0$ while the solution fails
to be log-concave. Appendix~\ref{app:parameter} proves the continuity in the
fractional order of the boundary quotient used in
Section~\ref{sec:continuation}.

\section{Preliminaries}\label{sec:preliminaries}

\subsection{Normalization and weak solutions}

We denote by $B_R(z)$ the open ball of radius $R$ centered at $z$,
and write $B_R=B_R(0)$. For a real number $t$, set
$t_+=\max\{t,0\}$. We use $\langle\xi\rangle=(1+|\xi|^2)^{1/2}$
in any Euclidean frequency space.

For sufficiently regular bounded functions,
\begin{equation}\label{eq:singular-integral}
 P_\alpha v(x)=c_{n,\alpha}\PV\int_{\R^n}
 \frac{v(x)-v(y)}{|x-y|^{n+\alpha}}\dd y,
 \qquad
 c_{n,\alpha}=
 \frac{\alpha 2^{\alpha-1}\Gamma((n+\alpha)/2)}
 {\pi^{n/2}\Gamma(1-\alpha/2)}.
\end{equation}
Set $s=\alpha/2$ and recall the zero-exterior space
\[
 \V_s(\Omega)=\{v\in H^s(\R^n):v=0\text{ a.e. on }\R^n\setminus \Omega\}.
\]
The variational problem below is written for real functions. On complex
Sobolev spaces we use its sesquilinear extension, conjugating the
second argument of the energy and the test function on the right.
The associated real bilinear form is
\begin{equation}\label{eq:energy}
 \E_\alpha(v,w)=\frac{c_{n,\alpha}}2
 \iint_{\R^n\times\R^n}
 \frac{(v(x)-v(y))(w(x)-w(y))}{|x-y|^{n+\alpha}}
 \dd x\dd y.
\end{equation}
We use the unitary Fourier transform
\[
 \widehat v(\xi)=(2\pi)^{-n/2}\int_{\R^n}
 e^{-ix\cdot\xi}v(x)\dd x.
\]
With this convention, the form also equals
\begin{equation}\label{eq:fourier-energy}
 \E_\alpha(v,w)=\int_{\R^n}|\xi|^\alpha
 \widehat v(\xi)\overline{\widehat w(\xi)}\dd\xi.
\end{equation}
At the endpoint we set $P_2=-\Delta$ and define
\begin{equation}\label{eq:classical-energy}
\V_1(\Omega)=\{v\in H^1(\R^n):v=0\text{ a.e. on }\Omega^c\},
 \qquad \E_2(v,w)=\int_{\R^n}Dv\cdot Dw\dd x.
\end{equation}
In either case, the energy norm is
$\|v\|_{\E_\alpha}:=\E_\alpha(v,v)^{1/2}$ on $\V_{\alpha/2}(\Omega)$.
For a smooth domain, $\V_1(\Omega)$ is the space of zero extensions of
$H_0^1(\Omega)$. Formula \eqref{eq:fourier-energy} remains valid at
$\alpha=2$ by Plancherel's theorem.
For $0<\alpha<2$, the weak formulation of \eqref{eq:problem} is
\begin{equation}\label{eq:weak}
 u_{\alpha,\Omega}\in\V_s(\Omega),\qquad
 \E_\alpha(u_{\alpha,\Omega},v)=\int_{\Omega}v\dd x
 \quad\text{for all }v\in\V_s(\Omega).
\end{equation}

If $\Omega\subset B_R$, integration in \eqref{eq:energy} over
$x\in \Omega$ and $|y|>2R$ gives
\begin{equation}\label{eq:poincare}
 \|v\|_{L^2(\R^n)}^2\leq C_{n,\alpha,R}\E_\alpha(v,v),
 \quad v\in\V_s(\Omega).
\end{equation}
It follows that for each fixed $0<\alpha<2$ the energy norm is
equivalent to the $H^s$ norm on $\V_s(\Omega)$. At $\alpha=2$ we use
the classical Poincar\'e inequality for $\E_2$ on $\V_1(\Omega)$;
we do not need an estimate in \eqref{eq:poincare} uniform up to $2$.
In each case the Lax--Milgram theorem gives a unique weak solution.
Testing the weak equation with the negative part of $u_{\alpha,\Omega}$
gives $u_{\alpha,\Omega}\geq0$. Indeed, for real $a,b$,
$(a-b)(a^--b^-)\leq-|a^--b^-|^2$ and
$(a-b)(a_+-b_+)\geq|a_+-b_+|^2$. The latter inequality gives
the comparison principle and domain monotonicity:
\begin{equation}\label{eq:monotonicity}
 \Omega_1\subset \Omega_2\quad\Longrightarrow\quad
 0\leq u_{\alpha,\Omega_1}\leq u_{\alpha,\Omega_2}
 \quad\text{a.e. in }\R^n.
\end{equation}

We will use the explicit ball solution
\begin{equation}\label{eq:ball}
 u_{2s,B_R(z)}(x)=\gamma_{n,s}(R^2-|x-z|^2)_+^s,
 \qquad
 \gamma_{n,s}=
 \frac{\Gamma(n/2)}{4^s\Gamma(1+s)\Gamma(n/2+s)}.
\end{equation}
For $0<s<1$, this is the power-function identity of Dyda
\cite{Dyda}, with the normalization \eqref{eq:singular-integral}.
The formula also holds at $s=1$, since $\gamma_{n,1}=1/(2n)$.
Comparison with an enclosing ball gives an $L^\infty$ bound for
$u_{\alpha,\Omega}$. Comparison with balls compactly contained in $\Omega$
gives positivity at every interior point for its smooth
representative. Interior elliptic regularity for $P_\alpha$, applied
with cutoffs, gives $u_{\alpha,\Omega}\in C^\infty(\Omega)$. The low-frequency
part of the symbol has a smooth kernel on compact sets; the
high-frequency part is elliptic of order $\alpha$. Contributions
from values supported away from a smaller interior set are smooth
there. Iterating the local Sobolev gain gives all interior derivatives.

The normalization also gives the scaling law
\begin{equation}\label{eq:scaling}
 u_{\alpha,r\Omega+b}(x)=r^\alpha
 u_{\alpha,\Omega}\bigl((x-b)/r\bigr),\qquad r>0.
\end{equation}

The following density lemma extends identities from smooth interior
tests to the weak solution space. It is used for both the slab
comparison and convex exhaustion.

\subsection{Density of smooth compactly supported functions}

\begin{lemma}\label{lem:density}
If $\Omega$ is a bounded convex domain, then
$C_c^\infty(\Omega)$ is dense in $\V_s(\Omega)$ in $H^s(\R^n)$ for every $0<s<1$.
\end{lemma}

\begin{proof}
Translate the domain so that $B_r\subset \Omega$ for some $r>0$.
For $v\in\V_s(\Omega)$ and $0<\lambda<1$, set $v_\lambda(x)=v(x/\lambda)$.
Its support is contained in $\lambda\overline{\Omega}$. Convexity and
$B_r\subset \Omega$ imply
\[
 \lambda\overline{\Omega}+(1-\lambda)B_r\subset \Omega.
\]
The inclusion follows from the supporting half-spaces of
$\Omega$, since their support values are at least $r$ after normalization of
their outward normals. Hence
$\dist(\lambda\overline{\Omega},\Omega^c)\geq(1-\lambda)r$; in particular,
$B_{(1-\lambda)r}(\lambda x)\subset \Omega$ for $x\in\overline{\Omega}$.
Strong continuity of dilations in $H^s(\R^n)$ gives
$v_\lambda\to v$ as $\lambda\uparrow1$; it follows first for smooth
functions by their Fourier transforms and then for all $H^s$ functions
by density and uniform boundedness of dilations near $1$.
For fixed $\lambda$, mollification with radius smaller than
$(1-\lambda)r/2$ approximates $v_\lambda$ in $H^s$ by functions in
$C_c^\infty(\Omega)$. A diagonal choice proves the assertion.
\end{proof}

\subsection{A slab barrier}

The following estimate gives the boundary continuity needed for
truncation on positive superlevel sets. It requires no boundary
derivatives.

\begin{proposition}\label{prop:slab}
Let $\Omega\subset\R^n$ be a bounded convex domain, $L=\diam \Omega$, and
$d(x)=\dist(x,\Omega^c)$. For $0<\alpha<2$,
\begin{equation}\label{eq:slab-bound}
 0<u_{\alpha,\Omega}(x)
 \leq\frac{[d(x)(L-d(x))]^{\alpha/2}}{\Gamma(1+\alpha)}
 \leq\frac{L^{\alpha/2}d(x)^{\alpha/2}}{\Gamma(1+\alpha)},
 \quad x\in \Omega.
\end{equation}
Consequently, the zero extension of $u_{\alpha,\Omega}$ belongs to $C(\R^n)$,
and every positive superlevel set has compact closure in $\Omega$.
\end{proposition}

\begin{proof}
Fix $x\in \Omega$, choose a nearest point $z\in\partial\Omega$, and set
$d=|x-z|$ and $\nu=(x-z)/d$. The ball $B_d(x)$ lies in $\Omega$ and touches
$\partial\Omega$ at $z$. A supporting hyperplane of $\Omega$ at $z$ also supports
this ball, so its inward unit normal is $\nu$. Since $L$ is the diameter,
\[
 \Omega\subset\{y:0<(y-z)\cdot\nu<L\}.
\]
With $s=\alpha/2$, define
\[
 V(y)=\frac{[\tau(L-\tau)]_+^s}{\Gamma(1+2s)},
 \qquad \tau=(y-z)\cdot\nu.
\]
The one-dimensional case of \eqref{eq:ball}, together with the duplication
formula for the gamma function, gives $P_{2s}^{(1)}V=1$ for $0<\tau<L$.
Integration of the kernel in the $n-1$ tangential variables gives
$c_{n,2s}\int_{\R^{n-1}}(|\eta|^2+t^2)^{-(n+2s)/2}\dd\eta
=c_{1,2s}|t|^{-1-2s}$. Therefore $P_{2s}^{(n)}V=1$ throughout the slab.

The slab profile has unbounded tangential support, so we justify its
use in the weak comparison.
The interval profile belongs to $H^s(\R)$: near either endpoint it is
a smooth positive multiple of $t_+^s$, whose local Gagliardo seminorm
is finite for $0<s<1$: setting $y=xt$ on $0<y<x$ reduces the inner
integral to $\int_0^1(1-t^s)^2(1-t)^{-1-2s}\dd t<\infty$,
and integration on $y<0$ gives $1/(2s)$ for each $x>0$.
This also covers $s=1/2$. After a compact tangential
cutoff, integration in the tangential variables shows that $V$ is
locally in $H^s(\R^n)$. Choose $0\leq\chi\leq1$ in
$C_c^\infty(\R^n)$, equal to $1$ on a neighborhood of $\overline{\Omega}$,
and write $V_0=\chi V$, $V_\infty=(1-\chi)V$.
Then $V_0\in H^s(\R^n)$ and
$r_0:=\dist(\overline{\Omega},\supp V_\infty)>0$ whenever $V_\infty\ne0$.
For $x\in \Omega$ the tail is the absolutely convergent integral
\[
 P_{2s}V_\infty(x)
 =-c_{n,2s}\int_{\R^n}\frac{V_\infty(y)}{|x-y|^{n+2s}}\dd y,
 \qquad
 \|P_{2s}V_\infty\|_{L^\infty(\Omega)}
 \leq\frac{c_{n,2s}|\Sph^{n-1}|}{2s}
       \|V\|_\infty r_0^{-2s}.
\]
When $V_\infty=0$, the tail term is absent. Thus, for $\varphi\in\V_s(\Omega)$,
the functional
\[
 \E_{2s}(V,\varphi):=\E_{2s}(V_0,\varphi)
                 +\int_{\Omega}(P_{2s}V_\infty)\varphi\dd x
\]
is continuous in the $H^s$ norm, by Cauchy--Schwarz for the first
term and $\|\varphi\|_{L^1(\Omega)}\leq |\Omega|^{1/2}\|\varphi\|_2$ for the second.
Its value on $C_c^\infty(\Omega)$ is $\int_{\Omega}\varphi$, so
\cref{lem:density} extends the identity to every $z\in\V_s(\Omega)$.
In particular,
$q=(u_{2s,\Omega}-V)_+=(u_{2s,\Omega}-V_0)_+\in\V_s(\Omega)$ is an admissible
test. The double integral defining $\E_{2s}(u_{2s,\Omega}-V,q)$ is finite:
its local part is controlled by the $H^s$ norms, and the remaining
part by the displayed tail bound. The scalar inequality
$(a-b)(a_+-b_+)\geq|a_+-b_+|^2$ therefore gives
\[
 0=\E_{2s}(u_{2s,\Omega}-V,q)\geq\E_{2s}(q,q).
\]
Thus $q=0$. Evaluating $V$ at $x$ gives the first upper
bound in \eqref{eq:slab-bound}; replacing $L-d(x)$ by $L$ gives
the second.
Interior continuity and this bound prove continuity across $\partial\Omega$.
Indeed, $u_{\alpha,\Omega}(x)>t$ implies
$d(x)>[t\Gamma(1+\alpha)]^{2/\alpha}/L$. This gives the assertion
about positive superlevel sets.
\end{proof}

\section{An affine commutator and a weighted integral identity}\label{sec:identity}

Suppose that a concave function $w$ has $w_{ee}(0)=0$ in some unit
direction $e$, with $w(0)>0$. We use the affine field $X(y)=e+by$,
where $b=w_e(0)/w(0)$. We first compute the commutator identity
for general $b$ and then choose this value of $b$ in the weighted
integral identity.

\subsection{An affine commutator identity}

Fix a unit vector $e$ and real numbers $b$ and $m$. Put
\begin{equation}\label{eq:affine-operators}
 X(y)=e+by,\qquad E_b=X\cdot D,\qquad
 T_b=X_iX_j\partial_{ij}=E_b^2-bE_b,
\end{equation}
where repeated coordinate indices are summed. Define
\begin{equation}\label{eq:adapted-operator}
 \mathfrak D_{m,b}
 =T_b-2(m-1)bE_b+m(m-1)b^2
 =(E_b-mb)(E_b-(m-1)b).
\end{equation}

\begin{lemma}[Affine commutator]\label{lem:commutator}
Let $0<\alpha<2$ and $\gamma=\alpha-m+1$. On compactly
supported distributions, with $P_\alpha$ interpreted by duality,
\begin{equation}\label{eq:commutator}
 P_\alpha\mathfrak D_{m,b}
 =\bigl[T_b+2\gamma bE_b+\gamma(\gamma-1)b^2\bigr]P_\alpha.
\end{equation}
The identity also holds pointwise wherever the compactly supported
distribution is smooth.
\end{lemma}

\begin{proof}
Translation invariance gives $P_\alpha\partial_e=\partial_eP_\alpha$.
Differentiating the scaling identity
$P_\alpha[f(\lambda\cdot)](y)=
\lambda^\alpha(P_\alpha f)(\lambda y)$ at $\lambda=1$ gives
\[
 P_\alpha(y\cdot Df)=(y\cdot D+\alpha)P_\alpha f.
\]
Hence $P_\alpha E_b=(E_b+\alpha b)P_\alpha$. Applying this twice
in the factorization \eqref{eq:adapted-operator}, we obtain
\[
 P_\alpha\mathfrak D_{m,b}
 =(E_b+(\gamma-1)b)(E_b+\gamma b)P_\alpha.
\]
Since $E_b^2=T_b+bE_b$, expansion gives \eqref{eq:commutator}.
The calculation holds first for smooth functions and extends by the
distributional scaling and translation identities to compactly
supported distributions. On a compact set where the original function
is smooth, its local part and the separated kernel for its remaining
compact support justify pointwise interpretation.
\end{proof}

\subsection{The weighted integral identity}

Let $\Omega_*$ be a bounded smooth convex domain containing $0$. In this
section assume that
\begin{equation}\label{eq:cap-assumptions}
 \begin{gathered}
 w\in C^\infty(\overline{\Omega_*}),\qquad
 w>0\ \text{in }\Omega_*,\qquad w=0\ \text{on }\partial\Omega_*,\\
 |Dw|>0\ \text{on }\partial\Omega_*,\qquad
 D^2w\leq0\ \text{in }\Omega_*,\qquad w_{ee}(0)=0.
 \end{gathered}
\end{equation}
Here $C^\infty(\overline{\Omega_*})$ means smoothness up to the boundary;
all differentiations below are also valid with a smooth extension to
a neighborhood. Set
\begin{equation}\label{eq:identity-variables}
 \begin{gathered}
 b=\frac{w_e(0)}{w(0)},\qquad A=-D^2w,\qquad
 Q=w-y\cdot Dw,\\
 G=w_e-bQ=X\cdot Dw-bw,\qquad
 Y=X+\frac GQy=e+\frac{w_e}{Q}y,\qquad
 K(y)=|y|^{-n-\alpha}.
 \end{gathered}
\end{equation}
The supporting-plane inequality for $w$, applied from $y$ to $0$,
gives
\begin{equation}\label{eq:positive-Q}
 Q(y)\geq w(0)>0,\quad y\in\overline{\Omega_*}.
\end{equation}
By \eqref{eq:positive-Q}, $Y=X+(G/Q)y$ is well defined.
Our choice of $b$ gives $G(0)=0$; moreover,
$DG(0)=D^2w(0)e=0$ since $D^2w(0)\leq0$ and $w_{ee}(0)=0$.

\begin{theorem}[Weighted identity]\label{thm:identity}
Under \eqref{eq:cap-assumptions}, let $m>0$, $0<\alpha<2$, and
$\gamma=\alpha-m+1$. Let $W_m$ equal $w^m$ in $\Omega_*$ and $0$
outside, and put $F=P_\alpha W_m$. Then
\begin{align}\label{eq:main-identity}
 F_{ee}(0)+2\gamma bF_e(0)+\gamma(\gamma-1)b^2F(0)
 =m c_{n,\alpha}\int_{\Omega_*} w^{m-1}K
 \left(A[Y,Y]+\gamma\frac{G^2}{Q}\right)\dd y.
\end{align}
The integral is absolutely convergent. If $\gamma\geq0$, its
integrand is nonnegative.
\end{theorem}

\begin{proof}
We first assume $m>1$. We shall apply \eqref{eq:commutator} at the
origin. Integrating \eqref{eq:main-divergence} will then give the
curvature and square terms in \eqref{eq:main-identity}. We then fix $w$ and $\Omega_*$ and vary $m$.

\smallskip\noindent\emph{Kernel singularity and chain rule.}
At the kernel singularity, $A\geq0$ and $A(0)[e,e]=0$ imply
$A(0)e=0$. The nonnegative
smooth function $A[e,e]$ has a local minimum at $0$, so
\[
 A(y)[e,e]=O(|y|^2),\qquad A(y)e=O(|y|),\qquad
 A(y)[X,X]=O(|y|^2).
\]
Also $DG=D^2w\,X=-AX$, so $G(0)=0$ and
$DG(0)=D^2w(0)e=0$, whence
\begin{equation}\label{eq:null-orders}
 G(y)=O(|y|^2),\qquad A(y)[Y,Y]=O(|y|^2).
\end{equation}
Thus the integral in \eqref{eq:main-identity} is locally bounded by a
constant times $\int_0^\rho r^{1-\alpha}\dd r$, which is finite
because $\alpha<2$. Near $\partial\Omega_*$, $K$, $A$, $Y$, $G$ and
$w^{m-1}$ are bounded for the real powers $m>1$ considered here, and $Q\geq w(0)>0$.

The chain rule and $X\cdot Dw=G+bw$ give
\begin{equation}\label{eq:power-chain}
 \mathfrak D_{m,b}(w^m)
 =m w^{m-1}\left(-A[X,X]+(m-1)\frac{G^2}{w}\right).
\end{equation}
The right side of \eqref{eq:power-chain} is $O(|y|^2)$ near $0$
and in particular vanishes there.

To evaluate the distributional identity \eqref{eq:commutator} at
the origin, choose $\chi\in C_c^\infty(\Omega_*)$ equal to $1$ near
$0$. The distribution $\mathfrak D_{m,b}W_m$ is the sum of
the compactly supported smooth function $\chi\mathfrak D_{m,b}(w^m)$
and an $L^1$ function supported away from $0$. Indeed, $m>1$
and $w$ vanishes to first order on the boundary, so $w^{m-2}$ is integrable.
The zero extension is $C^1$ across the boundary. At the origin the local
part vanishes to second order, and the separated part has a smooth potential
near $0$. Hence the distributional commutator can be evaluated pointwise there.

\smallskip\noindent\emph{Weighted divergence.}
Differentiating the expressions for $Q$ and $G$ in
\eqref{eq:identity-variables}, we obtain
\[
 y\cdot DQ=A[y,y],\qquad
 y\cdot DG=-A[X,y],\qquad y\cdot Dw=w-Q.
\]
Put $H=G^2/Q$. Then
\[
 y\cdot DH=-\frac{2G}{Q}A[X,y]-\frac{G^2}{Q^2}A[y,y]
          =A[X,X]-A[Y,Y]
\]
by the definition of $Y$. Substituting this identity into the product
rule and using $\operatorname{div}(Ky)=-\alpha K$, we obtain, with
$\gamma=\alpha-m+1$,
\begin{align}\label{eq:main-divergence}
 \operatorname{div}(Ky\,w^{m-1}H)
 &=Kw^{m-1}\left[-\alpha H
 +(m-1)\frac{w-Q}{w}H+y\cdot DH\right]\notag\\
 &=Kw^{m-1}\left(A[X,X]-A[Y,Y]-(m-1)\frac{G^2}{w}
 -\gamma\frac{G^2}{Q}\right).
\end{align}
All terms in this formula are integrable. The only potentially
singular boundary factor is $w^{m-2}$, which is integrable because
$w$ vanishes to first order and $m-2>-1$. 
By \eqref{eq:null-orders}, the integral of the absolute value of the
normal component over $\partial B_\rho$ is $O(\rho^{4-\alpha})$
and therefore tends to zero.

\smallskip\noindent\emph{Integration on positive levels.}
On the regular level sets $\{w=\varepsilon\}$, the remaining factors
and the surface areas are uniformly bounded. Hence the boundary integral
over $\{w=\varepsilon\}$ is $O(\varepsilon^{m-1})$. Integrating
\eqref{eq:main-divergence} over $\{w>\varepsilon\}\setminus B_\rho$
and letting first $\varepsilon\downarrow0$ and then $\rho\downarrow0$,
we obtain
\begin{equation}\label{eq:interior-rearrangement}
 \int_{\Omega_*} w^{m-1}K
 \left(A[X,X]-(m-1)\frac{G^2}{w}\right)\dd y
 =\int_{\Omega_*} w^{m-1}K
 \left(A[Y,Y]+\gamma\frac{G^2}{Q}\right)\dd y.
\end{equation}
By \eqref{eq:power-chain} and the vanishing of
$\mathfrak D_{m,b}W_m$ at $0$, the left-hand side of
\eqref{eq:interior-rearrangement}, multiplied by $m c_{n,\alpha}$,
equals $P_\alpha\mathfrak D_{m,b}W_m(0)$. Applying
\eqref{eq:commutator} at $0$ gives \eqref{eq:main-identity} for $m>1$.

\smallskip\noindent\emph{Continuation in the power.}
Fix $w,\Omega_*,e$ as in \eqref{eq:cap-assumptions}. In particular
$b,A,Y,Q,G$ are independent of $m$. For $\Re m>0$ put
$W_m=e^{m\log w}$ in $\Omega_*$ and $W_m=0$ outside. We claim that both
sides of \eqref{eq:main-identity} are holomorphic there. For a cutoff
supported in $\Omega_*$ and equal to one near $0$, the localized power
is holomorphic with values in $C_c^4$ on a fixed compact support.
The symmetric second-difference formula bounds the value of $P_\alpha$
and its first two derivatives there by the $C^4$ norm. For the
complementary part, the kernel and its first two derivatives have no
pole near the support at the evaluation point.

On each compact subset of the half-plane put $\eta=\min\Re m>0$.
Near the boundary, $w$ is comparable to the distance. All geometric
factors in the final integral are bounded and its $k$th parameter
derivative is dominated, for $w<1$, by
$Cw^{\eta-1}(1+|\log w|^k)$; the separated part on the left satisfies
the same bound. This majorant is integrable in a boundary collar.
Since $w(0)>0$, $w$ is bounded away from zero near the origin.
There \eqref{eq:null-orders} gives the radial majorant $Cr^{1-\alpha}$. Differentiation under the
integral is therefore valid on both sides. The identity theorem extends
the equality from real $m>1$ to $\Re m>0$. For real $m>0$ and
$\gamma\ge0$, the sign follows from $A\ge0$ and $Q>0$.
\end{proof}

\begin{remark}\label{rem:power-range}
For $0<m\le1$ the continuation is applied to the final integral in
\eqref{eq:main-identity}. Individual $w^{m-2}$ terms before the
divergence cancellation can fail to be integrable. At $m=1$ this
can also be checked directly. With $k=|Dw|$ and outward normal $\nu$,
the Hessian of the zero extension has boundary part
$k\nu\otimes\nu\,dS$. Its contribution to
$P_\alpha T_b W_1(0)$ is $-c_{n,\alpha}\int_{\partial\Omega_*}Kk(X\cdot\nu)^2\dd S$.
On the boundary $Q=k(y\cdot\nu)$ and $G=-k(X\cdot\nu)$, so the flux of
$KyG^2/Q$ is exactly $Kk(X\cdot\nu)^2$. This accounts for the boundary
term in the final identity at $m=1$. For constant forcing
the left side at a contact has the required sign for
\begin{equation}\label{eq:admissible-m}
 0\le\gamma=1+\alpha-m\le1
 \quad\Longleftrightarrow\quad \alpha\le m\le\alpha+1.
\end{equation}
\end{remark}

\begin{remark}[The limit as $\alpha\uparrow2$]\label{rem:identity-endpoint}
Fix $w$ as in \eqref{eq:cap-assumptions} and take $m=\alpha>1$, so that
$\gamma=1$. Set $J_\alpha=w^{\alpha-1}(A[Y,Y]+G^2/Q)$ in $\Omega_*$
and extend it by zero outside. By \eqref{eq:null-orders},
$J_\alpha(0)=0$ and $DJ_\alpha(0)=0$. Taylor expansion at the origin
and spherical averaging give
\[
 \lim_{\alpha\uparrow2}\alpha c_{n,\alpha}
 \int_{\R^n}\frac{J_\alpha(y)}{|y|^{n+\alpha}}\dd y
 =2\Delta J_2(0).
\]
Indeed, $c_{n,\alpha}\sim 2n(2-\alpha)/|\Sph^{n-1}|$, while the radial
integral of the quadratic term on $B_\rho$ is
$\rho^{2-\alpha}/(2-\alpha)$. Thus the right-hand side of
\eqref{eq:main-identity} can have a nonzero limit, although the
contribution from any fixed set away from the origin tends to zero.
In Section~\ref{sec:nondegeneracy} we use positivity on such a set
at a fixed order $\alpha<2$.
\end{remark}

\section{Hessian nondegeneracy under concavity}\label{sec:nondegeneracy}

We apply the integral identity on positive superlevel sets. A strictly
positive contribution from the direction of a chord will also cover
the endpoint at which the square term in \eqref{eq:main-identity} vanishes.

\subsection{A local estimate for truncation errors}

\begin{lemma}\label{lem:local-error}
Let $\Omega\subset\R^n$ be open, fix $0<\alpha<2$ and
$B_{3r}(x_0)\Subset \Omega$. Suppose that bounded measurable functions
$z_t$, for $0<t<t_*$, satisfy the following bounds with $C$
independent of $t$:
\[
 \|z_t\|_{L^\infty(\R^n)}\leq C t,\qquad
 \|z_t\|_{C^4(\overline B_{3r}(x_0))}\leq C t.
\]
Then
\begin{equation}\label{eq:local-error}
 \|P_\alpha z_t\|_{C^2(\overline B_r(x_0))}\leq C' t,
\end{equation}
where $C'$ may depend on $n,\alpha,r$, and $C$.
\end{lemma}

\begin{proof}
Choose a fixed cutoff $\chi\in C_c^\infty(B_{3r}(x_0))$ equal to
$1$ on $B_{2r}(x_0)$. The compactly supported function $\chi z_t$
has $C^4$ norm $O(t)$. For a bounded $C^2$ function $g$, the symmetric
formula
\[
 P_\alpha g(x)=\frac{c_{n,\alpha}}2\int_{\R^n}
 \frac{2g(x)-g(x+h)-g(x-h)}{|h|^{n+\alpha}}\dd h
\]
has a numerator bounded in absolute value by
$\|D^2g\|_\infty|h|^2$ near $h=0$ and by $4\|g\|_\infty$ for
all $h$. Since $\int_{|h|<1}|h|^{2-n-\alpha}\dd h$ and
$\int_{|h|>1}|h|^{-n-\alpha}\dd h$ are finite, integration gives
$\|P_\alpha g\|_\infty\leq C_{n,\alpha}\|g\|_{C^2}$.
Apply this to all derivatives of $\chi z_t$ of order at most two;
translation invariance permits these derivatives to commute with
$P_\alpha$. This bounds its contribution in \eqref{eq:local-error}.

The function $(1-\chi)z_t$ vanishes on $B_{2r}(x_0)$. On
$B_r(x_0)$ its fractional Laplacian is an integral whose kernel is
smooth in $x$, since $x$ is separated from $\supp((1-\chi)z_t)$.
Derivatives in $x$ of order $j\leq2$ are bounded by an integrable
multiple of $|x-y|^{-n-\alpha-j}$ on the support of $1-\chi$.
The global $L^\infty$ bound on $z_t$ makes each such derivative $O(t)$:
\[
 |D_x^jP_\alpha((1-\chi)z_t)(x)|
 \leq Ct\int_{|x-y|\geq r}|x-y|^{-n-\alpha-j}\dd y
 \leq C_{r,j}t,\quad j\leq2.
\]
Adding the two estimates gives \eqref{eq:local-error}. The resulting
$C^2$ function on $B_r(x_0)$ represents the distribution $P_\alpha z_t$.
\end{proof}

\subsection{Strict positivity at a null direction}

For a unit vector $e$, define the differential expression
\begin{equation}\label{eq:contact-op}
 L_{\gamma,b,e}f=f_{ee}+2\gamma b f_e+\gamma(\gamma-1)b^2 f .
\end{equation}
Here $b$ is a scalar fixed at the point of evaluation.

\begin{theorem}[Strict inequality at a null direction]\label{thm:contact}
Let $\Omega$ be a bounded convex domain, $0<\alpha<2$, $m>0$, and
$\gamma=1+\alpha-m\ge0$. Suppose that $u\in C^\infty(\Omega)\cap C(\R^n)$
is positive in $\Omega$ and zero on its complement. Put $v=u^{1/m}$ and
$f=P_\alpha u$ in $\Omega$. If $v$ is concave in $\Omega$ and
$v_{ee}(x_0)=0$ for a unit vector $e$ and $x_0\in \Omega$, then
\begin{equation}\label{eq:strict-contact}
 L_{\gamma,b,e}f(x_0)>0,\qquad b=v_e(x_0)/v(x_0).
\end{equation}
\end{theorem}

\begin{proof}
Translate $x_0$ to $0$ and write $a=v(0)$. For $0<t<a/2$ put
\[
 \Omega_t(v)=\{v>t\},\qquad w_t=v-t\ \text{in }\Omega_t(v),\qquad
 U_t=(v-t)_+^m,\qquad b_t=\frac{v_e(0)}{a-t}.
\]
Positivity and continuity up to the zero boundary value give
$\overline{\Omega_t(v)}\Subset \Omega$. The superlevel is convex. A critical
point of $v$ maximizes $v$ by the supporting-plane inequality, so
$Dv$ never vanishes on $\{v=t\}$. Thus \eqref{eq:cap-assumptions} holds with $w=w_t$ and
$\Omega_*=\Omega_t(v)$, since $(w_t)_{ee}(0)=0$.

Set $M=\|v\|_\infty$. The error $z_t=u-U_t$ satisfies
\[
 0\le z_t\le
 \begin{cases}
   m M^{m-1}t,&m\ge1,\\
   t^m,&0<m<1.
 \end{cases}
\]
These estimates follow from the mean value theorem and the subadditivity
of the $m$th power, respectively. On a fixed ball $B_{3r}$ where
$v\ge3a/4$, we have $z_t=m\int_0^t(v-\tau)^{m-1}\dd\tau$, hence
$\|z_t\|_{C^4(\overline B_{3r})}=O(t)$. Taking
$t^{\min(1,m)}$ as the error parameter in \cref{lem:local-error} gives
\begin{equation}\label{eq:Ft-convergence}
 F_t:=P_\alpha U_t\longrightarrow f\quad\text{in }C^2(\overline B_r).
\end{equation}

In \eqref{eq:main-identity} applied to $w_t$, write $A=-D^2v$,
$Q_t=v-t-y\cdot Dv$ and $Y_t=e+(v_e/Q_t)y$. We have $Q_t\ge a-t$.
The integral is nonnegative, including at $\gamma=0$. To obtain a
strict lower bound, take the full chord
$\{re:r_-<r<r_+\}=\Omega\cap\mathbb Re$ and write $g(r)=v(re)$.
It is positive inside and vanishes at both endpoints. Since $g$ is
smooth and concave, $g''$ must be negative somewhere: if $g''$ vanished
identically, the two zero endpoint values would give $g\equiv0$.
Fix such a point $r_*$. It differs from $0$ since $g''(0)=0$. With
$Q_0=v-y\cdot Dv$ and $Y_0=e+(v_e/Q_0)y$, we have
\begin{equation}\label{eq:chord-positivity}
 Y_0(re)=\frac{g(r)}{g(r)-rg'(r)}e,\qquad
 A[Y_0,Y_0](r_*e)
 =\frac{g(r_*)^2[-g''(r_*)]}{(g(r_*)-r_*g'(r_*))^2}>0 .
\end{equation}
By concavity, $g(r)-rg'(r)\ge a$. Choose a closed ball of positive
radius $B\Subset \Omega\setminus\{0\}$ about $r_*e$ and a constant $c>0$
such that $A[Y_0,Y_0]\ge2c$ on $B$. For small $t$, $B\subset\Omega_t(v)$
and $Y_t\to Y_0$ uniformly there. Hence $A[Y_t,Y_t]\ge c$ on $B$.
Put $h=\min_B v>0$ and $H=\max_B v$. For $t<h/2$ sufficiently small,
\eqref{eq:main-identity} gives
\[
 L_{\gamma,b_t,e}F_t(0)\ge
 m c_{n,\alpha}\,c\, |B|\,\min_B K\,
       \min_{h/2\le z\le H} z^{m-1}>0 .
\]
The right-hand side is independent of $t$ for every fixed $m>0$.
Letting $t\downarrow0$ and using \eqref{eq:Ft-convergence} and
$b_t\to b$ gives \eqref{eq:strict-contact}.
\end{proof}

\begin{corollary}[Torsion nondegeneracy]\label{thm:nondegeneracy}
Let $\Omega\subset\R^n$, $n\ge2$, be a bounded convex domain and 
$0<\alpha<2$. If $\alpha\le m\le\alpha+1$ and $u_{\alpha,\Omega}^{1/m}$ is
concave in $\Omega$, then its Hessian is negative definite there.
\end{corollary}
\begin{proof}
The hypotheses on $u$ in \cref{thm:contact} hold by \cref{prop:slab}
and interior regularity. For $f=1$, the expression
$L_{\gamma,b,e}1=\gamma(\gamma-1)b^2$ is nonpositive by
\eqref{eq:admissible-m}. A null direction would contradict
\eqref{eq:strict-contact}.
\end{proof}

\section{Continuation in the fractional order}\label{sec:continuation}

We prove the torsion inequality first on a fixed smooth uniformly
convex domain $\Omega$. The parameter in the continuation is the order
$\alpha$ of the equation. We estimate the Hessian of the same power
$u_{\alpha,\Omega}^{1/\alpha}$ for all $\alpha$ up to the classical endpoint.

\subsection{Boundary regularity on a fixed smooth domain}\label{subsec:parameter}

Let $\Omega$ be a fixed bounded $C^\infty$ domain. It need not be convex
in the following lemma. Write $s=\alpha/2$ and $U_s=u_{2s,\Omega}$ for $0<s\leq1$,
with $U_1=u_{2,\Omega}$ defined by the classical Dirichlet problem.
Fix a function $\delta\in C^\infty(\overline{\Omega})$ positive in $\Omega$
and equal to the distance to $\partial\Omega$ in a boundary neighborhood.
We use $\overline H^N(\Omega)$ for restrictions of ambient $H^N$ functions
to $\Omega$, with their quotient norm.

\begin{lemma}[Parameter-uniform boundary regularity]\label{lem:parameter}
For every $s\in(0,1]$ there is $\psi_s\in C^\infty(\overline{\Omega})$ such that
\begin{equation}\label{eq:quotient}
 U_s=\delta^s\psi_s\quad{\rm in }\,\, \Omega.
\end{equation}
The map $s\mapsto\psi_s$ is continuous from $(0,1]$ to
$C^2(\overline{\Omega})$. For every $s_0\in(0,1)$ and $J=[s_0,1]$, there are
constants $m_J,M_J>0$ such that
\begin{equation}\label{eq:quotient-bounds}
 \inf_{s\in J}\inf_{\overline{\Omega}}\psi_s\geq m_J,
 \qquad
 \sup_{s\in J}\|\psi_s\|_{C^2(\overline{\Omega})}\leq M_J.
\end{equation}
In particular, $s\mapsto U_s$ is continuous in $C^2(K)$ for every
$K\Subset \Omega$, including at $s=1$, and
\[
 \frac{U_s}{\delta^s}\longrightarrow\frac{U_1}{\delta}
 \quad{\rm in }\,\,C^2(\overline{\Omega})\quad{\rm as }\,\,s\uparrow1.
\]
\end{lemma}

For fixed $s\in(0,1)$, boundary H\"older regularity for the quotient
is given in \cite{RosOtonSerra}; smoothness for smooth data on smooth
domains follows from \cite{Grubb}.
For differentiability of the unweighted solution in $L^\infty(\Omega)$ see
\cite{JarohsSaldanaWeth,JarohsSaldanaWethEndpoint}.
To obtain continuity as $s$ varies,
the proof in Appendix~\ref{app:parameter} establishes continuity of the
reduced operators on a fixed Sobolev space by exact support-preserving
order reductions. An integral formula in the normal variable gives the
$C^2$ estimate for $u_{2s,\Omega}/\delta^s$. At $s=1$, coercivity follows from
the classical Dirichlet energy. The constants may depend on the
positive lower endpoint $s_0$.

Put $v_\alpha=u_{\alpha,\Omega}^{1/\alpha}$. Raising \eqref{eq:quotient}
to the power $1/\alpha$ gives
\begin{equation}\label{eq:transformed-quotient}
 v_\alpha=\delta^{1/2}\phi_\alpha,\qquad
 \phi_\alpha=\psi_{\alpha/2}^{1/\alpha}.
\end{equation}
Fix a compact interval $I\subset(0,2]$. By \eqref{eq:quotient-bounds},
the values of $\psi_{\alpha/2}$ lie in a compact subinterval of
$(0,\infty)$ for $\alpha\in I$. The chain rule applied to
$(z,p)\mapsto z^p$ shows that $\alpha\mapsto\phi_\alpha$ is continuous
in $C^2(\overline{\Omega})$ and
\begin{equation}\label{eq:phi-bounds}
 \inf_{\alpha\in I}\min_{\overline{\Omega}}\phi_\alpha>0,\qquad
 \sup_{\alpha\in I}\|\phi_\alpha\|_{C^2(\overline{\Omega})}<\infty.
\end{equation}

\subsection{Uniform Hessian estimates near the boundary}\label{subsec:boundary-neighborhood}

We next estimate the Hessian of $\delta^\beta\phi$ near $\partial\Omega$.
Here we use uniform convexity to estimate $D^2\delta$ in tangential
directions. The choices $\beta=1/2$ and $\beta=\alpha/2$
give the estimates for $v_\alpha$ and $u_{\alpha,\Omega}$, respectively,
on the order intervals for which $0<\beta_-\leq\beta\leq\beta_+<1$.

\begin{proposition}[Hessian estimate near the boundary]\label{prop:boundary-neighborhood}
Suppose that $\Omega$ is smooth and uniformly convex. Let
$f_\tau=\delta^{\beta_\tau}\phi_\tau$ be a family satisfying
\[
 0<\beta_-\leq\beta_\tau\leq\beta_+<1,
 \qquad \phi_\tau\geq a>0,
 \qquad \|\phi_\tau\|_{C^2(\overline{\Omega})}\leq M.
\]
There are $\rho,c>0$, uniform in $\tau$, such that for
$x\in \Omega$ with $r=\dist(x,\partial\Omega)<\rho$ and
$\xi=T+t\nu$, 
\begin{equation}\label{eq:boundary-neighborhood}
 -D^2f_\tau(x)[\xi,\xi]
 \geq c\bigl(r^{\beta_\tau-1}|T|^2+r^{\beta_\tau-2}t^2\bigr),
\end{equation}
where $\nu=D\delta(x)$ is the inward unit normal
to the parallel hypersurface and $T\perp\nu$.
\end{proposition}

\begin{proof}
Choose $\rho$ below the normal injectivity radius and small enough
that $1-r\kappa_i(z)>0$ for all boundary points and $0<r<\rho$.
Let $z$ be the boundary point nearest to $x$, and take principal
directions at $z$ as the tangential basis. Denote the outward principal
curvatures by $\kappa_i\geq\kappa_0>0$. In these coordinates,
\begin{equation}\label{eq:distance-hessian}
 D^2\delta[\nu,\cdot]=0,\qquad
 D^2\delta[T,T]=-\sum_{i=1}^{n-1}
 \frac{\kappa_i}{1-r\kappa_i}T_i^2\leq-\kappa_0|T|^2.
\end{equation}
For fixed $\tau$ write $\beta=\beta_\tau$, $\phi=\phi_\tau$, and
$f=r^\beta\phi$. Differentiating twice gives
\begin{align}\label{eq:factor-hessian}
 D^2f={}&r^\beta D^2\phi
 +\beta r^{\beta-1}(D\delta\otimes D\phi+D\phi\otimes D\delta)
 \notag\\
 &+\beta r^{\beta-1}\phi D^2\delta
 -\beta(1-\beta)r^{\beta-2}\phi D\delta\otimes D\delta.
\end{align}
Evaluate \eqref{eq:factor-hessian} on $\xi=T+t\nu$ and change the
sign. By \eqref{eq:distance-hessian}, the term containing $D^2\delta$
is bounded below by $\beta\phi\kappa_0 r^{\beta-1}|T|^2$.
The last term gives $\beta(1-\beta)\phi r^{\beta-2}t^2$.
The term involving $D\phi$ is $-2\beta r^{\beta-1}tD\phi\cdot(T+t\nu)$.
Set
\[
 A_0=a\min_{\beta\in[\beta_-,\beta_+]}\beta(1-\beta)>0,
 \quad B_0=a\beta_-\kappa_0>0,
 \quad K_0=2\beta_+M.
\]
Increasing $M$, if necessary, so that it bounds $|D\phi|$ and
the operator norm of $D^2\phi$, we obtain
\begin{align}\label{eq:boundary-neighborhood-raw}
 -D^2f[\xi,\xi]\geq r^{\beta-2}
 \bigl[(A_0-K_0r-Mr^2)t^2+(B_0r-Mr^2)|T|^2-K_0r|t||T|\bigr].
\end{align}
Young's inequality gives
$K_0r|t||T|\leq A_0t^2/4+(K_0^2/A_0)r^2|T|^2$.
Choose $\rho>0$ so that $\{0<\delta<\rho\}$ lies in this
tubular neighborhood and
\[
 K_0\rho+M\rho^2\leq A_0/4,
 \qquad (M+K_0^2/A_0)\rho\leq B_0/2.
\]
Substituting these inequalities into \eqref{eq:boundary-neighborhood-raw}
gives \eqref{eq:boundary-neighborhood} with $c=\min\{A_0,B_0\}/2$.
Both $c$ and $\rho$ are independent of $\tau$.
\end{proof}

\subsection{Continuation of the sharp power from the classical endpoint}\label{subsec:classical-stability}

We first recall strict negativity of the Hessian of the square root of the
classical torsion function. Kennington \cite[Theorem 4.1(ii)]{Kennington} proved square-root
concavity. Strict negativity then follows from the constant-rank theorem of
Caffarelli and Friedman \cite{CaffarelliFriedman} in dimension two and its
extension to higher dimensions by Korevaar and Lewis \cite{KorevaarLewis}.
See also Bian and Guan \cite[Corollary~1.3]{BianGuan}. For a proof by deformation using convexity
estimates, see Ma, Shi and Ye \cite{MaShiYe} and the discussion following
Corollary~1.2 in Jia, Ma and Shi \cite{JiaMaShiTorsion}.

\begin{lemma}[Classical square-root concavity]\label{lem:classical-concavity}
Let $\Omega$ be a bounded convex domain and let
$-\Delta u_{2,\Omega}=1$ in $\Omega$, with $u_{2,\Omega}=0$ on $\partial\Omega$.
Then $\sqrt{u_{2,\Omega}}$ is concave and
\begin{equation}\label{eq:classical-strictness}
 D^2\sqrt{u_{2,\Omega}}<0\quad{\rm in }\,\,\Omega.
\end{equation}
\end{lemma}

\begin{proposition}\label{prop:smooth-optimal}
Let $\Omega\subset\R^n$, $n\ge2$, be bounded, smooth and uniformly convex.
Then $D^2v_\alpha<0$ in $\Omega$ for $0<\alpha\le2$. For each $a\in(0,2)$
there are $\rho,c>0$, depending on $\Omega$ and $a$, such that
\begin{equation}\label{eq:endpoint-boundary-gap}
 -D^2v_\alpha(x)[T+t\nu,T+t\nu]
 \ge c\bigl(r^{-1/2}|T|^2+r^{-3/2}t^2\bigr),
 \quad a\le\alpha\le2,\ 0<r<\rho.
\end{equation}
Here $r=\dist(x,\partial\Omega)$, $\nu=D\delta(x)$, and $T\perp\nu$.
\end{proposition}
\begin{proof}
Fix $0<a<2$. By \eqref{eq:transformed-quotient} and \eqref{eq:phi-bounds}
we may apply \cref{prop:boundary-neighborhood} with $\beta=1/2$ on
$[a,2]$. This gives \eqref{eq:endpoint-boundary-gap}. Choose $\rho<1$
small enough that $K=\{x\in \Omega:\dist(x,\partial\Omega)\ge\rho\}$ is nonempty.

Let $S$ be the set of $\alpha\in[a,2]$ for which $v_\alpha$ is
concave in $\Omega$. Lemma~\ref{lem:classical-concavity} gives $2\in S$.
By \cref{lem:parameter}, $v_\alpha$ depends continuously on $\alpha$
in $C^2$ on every compact subset of $\Omega$. Passing to the limit in
$D^2v_\alpha\le0$ shows that $S$ is closed.

Let $\alpha_*\in S$. If $\alpha_*<2$, take $m=\alpha_*$ in
\cref{thm:nondegeneracy}. In this case $\gamma=1$ and
$L_{1,b,e}1=0$, so a null direction contradicts \eqref{eq:strict-contact}.
Thus $-D^2v_{\alpha_*}>0$ in $\Omega$. For $\alpha_*=2$ the same
inequality follows from \eqref{eq:classical-strictness}. In either case
\[
 \lambda_*=\min_{x\in K,\ |e|=1}(-v_{\alpha_*,ee}(x))>0.
\]
By continuity in $C^2(K)$, $-D^2v_\alpha\ge(\lambda_*/2)\Id$ on $K$
for $\alpha$ sufficiently close to $\alpha_*$ in $[a,2]$.
Estimate \eqref{eq:endpoint-boundary-gap} applies on $\Omega\setminus K$
for the same $\alpha$. This proves that $S$ is relatively open. Hence
$S=[a,2]$, and the strict inequality just proved holds at every member.
Since $a>0$ was arbitrary, the assertion follows.
\end{proof}

The same continuation on compact subintervals of $(0,2)$ may start
at $\alpha=1$, using the strict Hessian inequality of Li and Shi
\cite{LiShi}. In that proof of the fractional-order assertion,
\cref{lem:parameter} is used only at interior orders.

\section{General convex domains and consequences}\label{sec:general}

The continuation argument on a fixed domain uses a positive lower curvature
bound. Along a smooth exhaustion of a general convex domain, this bound
may tend to zero. Energy convergence allows us to pass the
concavity inequality to the limit. We then apply \cref{thm:nondegeneracy}
on the limiting domain to obtain a negative definite Hessian.

\subsection{Exhaustion by smooth and uniformly convex domains}

\begin{lemma}\label{lem:exhaustion}
Every bounded convex domain $\Omega\subset\R^n$ admits an exhaustion
\begin{equation}\label{eq:exhaustion}
 \Omega_j\Subset \Omega_{j+1}\Subset \Omega,\qquad
 \bigcup_{j=1}^\infty \Omega_j=\Omega,
\end{equation}
where each $\Omega_j$ is bounded with $C^\infty$ boundary and is uniformly
convex. The curvature lower bound for $\Omega_j$ may depend on $j$.
\end{lemma}

\begin{proof}
Translate $\Omega$ so that $B_r\subset \Omega\subset B_R$, and let
\[
 p(x)=\inf\{t>0:x\in t\Omega\}
\]
be its Minkowski functional. It is convex, globally Lipschitz, and
satisfies
\[
 \frac{|x|}{R}\leq p(x)\leq\frac{|x|}{r},\qquad \Omega=\{p<1\}.
\]
Its Lipschitz property follows from subadditivity:
$p(x)-p(y)\leq p(x-y)\leq|x-y|/r$, and the reverse inequality
follows by interchanging $x$ and $y$.
Let $G_\varepsilon$ be the heat kernel at time $\varepsilon>0$ and
put
\[
 q_\varepsilon=G_\varepsilon*p+\varepsilon|x|^2.
\]
This is a smooth strongly convex proper function, with
$D^2q_\varepsilon\geq2\varepsilon\Id$.
Jensen's inequality gives $G_\varepsilon*p\geq p$.
Moreover, if $0<\varepsilon'<\varepsilon$, the heat semigroup
property and convexity give
\[
 G_\varepsilon*p
 =G_{\varepsilon-\varepsilon'}*(G_{\varepsilon'}*p)
 \geq G_{\varepsilon'}*p,
 \qquad q_\varepsilon\geq q_{\varepsilon'}.
\]
Also $q_\varepsilon\to p$ locally uniformly as
$\varepsilon\downarrow0$.

Choose a strictly decreasing sequence $\varepsilon_j\downarrow0$ so small
that $q_{\varepsilon_j}(0)<1-\varepsilon_j$, and set
\[
 \Omega_j=\{q_{\varepsilon_j}<1-\varepsilon_j\}.
\]
The inequality $q_{\varepsilon_j}\geq p$ shows
$\overline{\Omega_j}\subset\{p\leq1-\varepsilon_j\}\Subset \Omega$;
each $\Omega_j$ is convex as a sublevel set. Monotonicity in
$\varepsilon$ gives, on $\overline{\Omega_j}$,
$q_{\varepsilon_{j+1}}\leq q_{\varepsilon_j}
\leq1-\varepsilon_j<1-\varepsilon_{j+1}$, hence
$\overline{\Omega_j}\subset \Omega_{j+1}$. The boundary level lies strictly above the minimum of the strongly
convex function, so its gradient does not vanish there. Thus $\partial\Omega_j$ is
$C^\infty$. For a tangent vector $T$ to this level set, its second
fundamental form with outward normal is
\[
 \mathrm{II}_j(T,T)=
 \frac{D^2q_{\varepsilon_j}[T,T]}{|Dq_{\varepsilon_j}|}
 \geq\frac{2\varepsilon_j}{\max_{\partial\Omega_j}|Dq_{\varepsilon_j}|}|T|^2.
\]
Each lower bound is positive. Local uniform convergence of $q_\varepsilon$ to $p$ proves the
exhaustion property: for $K\Subset \Omega$, put
$\delta_K=1-\max_Kp>0$. Then
$\max_Kq_{\varepsilon_j}<1-\varepsilon_j$ for all large $j$.
Thus every compact subset of $\Omega$ lies in $\Omega_j$ eventually,
proving \eqref{eq:exhaustion}.
\end{proof}

\subsection{Energy convergence under convex exhaustion}

\begin{proposition}[Exhaustion with a fixed right-hand side]\label{prop:energy-limit}
Let $\Omega$ be a bounded convex domain, $\Omega_j$ an exhaustion as in
\eqref{eq:exhaustion}, and $0<\alpha<2$. For nonnegative $f\in L^\infty(\Omega)$
let $u_j,u$ solve \eqref{eq:poisson} in $\Omega_j,\Omega$, respectively,
with $f$ restricted to each domain. With zero extensions, one has
\begin{equation}\label{eq:energy-convergence}
 u_j\longrightarrow u\quad{\rm in }\,\,H^{\alpha/2}(\R^n),\qquad
 u_j^p\longrightarrow u^p\quad{\rm in }\,\,L^2(\Omega),\quad p>0.
\end{equation}
If each $u_j^p$ admits a continuous concave representative on $\Omega_j$
for a fixed $p>0$, then $u^p$ admits one on $\Omega$.
\end{proposition}
\begin{proof}
Put $s=\alpha/2$. Every compact subset of $\Omega$ lies in $\Omega_j$ for all
large $j$. By \cref{lem:density},
\begin{equation}\label{eq:space-union}
 \overline{\bigcup_j\V_s(\Omega_j)}^{\,H^s(\R^n)}=\V_s(\Omega).
\end{equation}
Testing the two equations with the same $z\in\V_s(\Omega_j)$ gives
$\E_\alpha(u-u_j,z)=0$. By \eqref{eq:poincare} the energy norm
is equivalent to the $H^s$ norm on $\V_s(\Omega)$ and each $\V_s(\Omega_j)$
is closed in this norm. Thus
\[
 \|u-u_j\|_{\E_\alpha}
 =\inf_{z\in\V_s(\Omega_j)}\|u-z\|_{\E_\alpha}\longrightarrow0
\]
by \eqref{eq:space-union}. Comparison in the nested domains gives
$0\le u_j\le u_{j+1}\le u\le\|f\|_\infty u_{\alpha,\Omega}$ almost
everywhere. Strong $L^2$ convergence identifies the increasing limit
with $u$. The torsion bound and dominated convergence give the
second assertion of \eqref{eq:energy-convergence}.

Suppose now that the powers have continuous concave representatives
$v_j$ in $\Omega_j$. The inequalities $v_j\le v_{j+1}$ and
$v_j\le(\|f\|_\infty u_{\alpha,\Omega})^p$ hold everywhere in $\Omega_j$
by continuity. Hence $v(x)=\lim_{j:\,x\in \Omega_j}v_j(x)$ exists and is
finite for every $x\in \Omega$. Each closed segment in $\Omega$ eventually lies
in a single $\Omega_j$. Passing to the limit on this segment proves the
concavity of $v$, and a finite concave function is continuous in $\Omega$.
By \eqref{eq:energy-convergence}, $v=u^p$ almost everywhere.
\end{proof}

\begin{proof}[Proof of the Hessian assertion in \cref{thm:main}]
Fix $\alpha\in(0,2)$ and take the exhaustion of \cref{lem:exhaustion}.
The powers $u_{\alpha,\Omega_j}^{1/\alpha}$ are concave by
\cref{prop:smooth-optimal}. Taking $f=1$ and $p=1/\alpha$ in \cref{prop:energy-limit} gives
concavity of $u_{\alpha,\Omega}^{1/\alpha}$ on $\Omega$. Its strict Hessian
inequality follows on the limiting domain itself from
\cref{thm:nondegeneracy} with $m=\alpha$. Positivity, interior
smoothness and continuous vanishing follow from \cref{sec:preliminaries}.
The upper bound for the universal exponent is proved in
\cref{sec:examples}.
\end{proof}

\subsection{Uniform estimates and stability of concavity on a fixed domain}

\begin{proof}[Proof of \cref{thm:stability}]
\smallskip\noindent\emph{A uniform lower bound for $-D^2(u_{\alpha,\Omega}^{p_\alpha})$.}
Fix a compact interval $I\subset(0,2]$, and choose $0<a<\min I$.
Take the collar of \eqref{eq:endpoint-boundary-gap} with $\rho<1$
and nonempty compact complement $K$. Both weights in the collar are at
least one. On $K$, \cref{lem:parameter,prop:smooth-optimal} give
\[
 \min_{\alpha\in I,\ x\in K,\ |e|=1}(-v_{\alpha,ee}(x))>0 .
\]
Together these estimates prove \eqref{eq:global-power-gap}.

\smallskip\noindent\emph{Ordinary strict concavity near order one.}
To prove concavity of $u_{\alpha,\Omega}$ itself, first choose a compact
interval $I_0\Subset(0,2)$ containing $1$ in its interior. Write
$u_{\alpha,\Omega}=\delta^{\alpha/2}\psi_{\alpha/2}$ for $\alpha\in I_0$.
The exponents $\alpha/2$ lie strictly between $0$ and $1$, so
\cref{prop:boundary-neighborhood} gives a boundary neighborhood on which
$D^2u_{\alpha,\Omega}<0$ for all those orders. At $\alpha=1$ the Hessian
is strictly negative on the remaining compact subset by
\cref{thm:main} at order one. Continuity in $C^2$ preserves
negative definiteness on that subset for $|\alpha-1|<\varepsilon_{\Omega}$, after
decreasing $\varepsilon_{\Omega}\in(0,1)$ if necessary.
The boundary and interior estimates prove ordinary strict concavity
for $1\leq\alpha<1+\varepsilon_{\Omega}$. For $0<\alpha\leq1$, it
follows from \cref{thm:main}.

\smallskip\noindent\emph{A uniform lower bound for $-D^2u_{\alpha,\Omega}$ on compact intervals of orders.}
Finally fix a compact interval $I\Subset(0,1+\varepsilon_{\Omega})$.
Since $0<\min I/2\leq\alpha/2\leq\max I/2<1$ for $\alpha\in I$,
apply \cref{lem:parameter,prop:boundary-neighborhood} to
$u_{\alpha,\Omega}=\delta^{\alpha/2}\psi_{\alpha/2}$. On a common
boundary neighborhood of width $\rho<1$, both weights in
\eqref{eq:boundary-neighborhood} are at least one; hence
$-D^2u_{\alpha,\Omega}\geq c\,\Id$ there for every $\alpha\in I$.
On the complementary compact subset, if nonempty, the least eigenvalue
of $-D^2u_{\alpha,\Omega}(x)$ is positive and continuous in $(x,\alpha)$.
It therefore has a positive minimum there for $\alpha\in I$. Together
with the boundary estimate, this proves the last assertion of \cref{thm:stability}.
\end{proof}

\begin{remark}[Dimension one and the ball]
For an interval $(a,b)$ the explicit solution is
\[
 u_{\alpha,(a,b)}(x)=
 \frac{[(x-a)(b-x)]^{\alpha/2}}{\Gamma(1+\alpha)}.
\]
Its $p_\alpha$ power is a positive constant times
$[(x-a)(b-x)]^{1/2}$, and has negative second derivative.
Indeed, for $q(x)=(x-a)(b-x)$ and $0<\beta<1$,
$(q^\beta)''=\beta(\beta-1)q^{\beta-2}(q')^2-2\beta q^{\beta-1}<0$.
Thus the main concavity assertion also holds in dimension one.
On a ball, \eqref{eq:ball} similarly gives
$u_{\alpha,B_R}^{p_\alpha}=C(R^2-|x|^2)^{1/2}$,
whose Hessian is negative definite. For these intervals and balls,
some powers larger than $p_\alpha$ remain concave. On a ball,
$u_{\alpha,B_R}^q$ is concave for every
$0<q\leq2/\alpha$; when $q>2/\alpha$ its radial second derivative
becomes positive near the boundary. Thus these examples do not
establish a universal optimal exponent.
\end{remark}

\subsection{Interior Hessian estimates, maxima, and positive level sets}

\begin{corollary}[Interior Hessian bounds and chord inequalities]\label{cor:interior}
Under the hypotheses of \cref{thm:main}, set
$v=u_{\alpha,\Omega}^{p_\alpha}$. For every nonempty compact set
$K\Subset \Omega$, there is $c_{\Omega,\alpha,K}>0$ such that
\begin{equation}\label{eq:interior-gap}
 -D^2v(x)\geq c_{\Omega,\alpha,K}\Id,\quad x\in K.
\end{equation}
If $K$ is convex, $x,y\in K$, and $0\leq\lambda\leq1$, then
\begin{align}\label{eq:strong-chord}
 v((1-\lambda)x+\lambda y)
 \geq{}(1-\lambda)v(x)+\lambda v(y)+\frac{c_{\Omega,\alpha,K}}2\lambda(1-\lambda)|x-y|^2.
\end{align}
In particular $u_{\alpha,\Omega}$ is $q$-concave for every
$0<q\leq p_\alpha$.
\end{corollary}

\begin{proof}
The smallest eigenvalue of $-D^2v$ is continuous and positive on
$K$, so it has a positive minimum. Along each segment in a convex
$K$, the function $v(z)+c_{\Omega,\alpha,K}|z|^2/2$ is concave.
Its chord inequality gives \eqref{eq:strong-chord} after expansion
of the squared norm. For the last assertion, compose the concave
positive function $v$ with the increasing concave function
$r\mapsto r^{q/p_\alpha}$.
\end{proof}

\begin{corollary}[Maximum and positive level sets]\label{cor:levels}
Under the hypotheses of \cref{thm:main}, $u=u_{\alpha,\Omega}$ has a
unique maximum point $x_*$ in $\Omega$, and $D^2u(x_*)<0$.
If $M=u(x_*)$, then for every $t\in(0,M)$ the set
$\Omega_t(u)=\{u>t\}$ has compact closure in $\Omega$, has $C^\infty$ boundary,
and is uniformly convex. The curvature bound may depend on $t$.
\end{corollary}

\begin{proof}
The continuous zero extension and positivity give an interior
maximum. The function $v=u^{p_\alpha}$ has the same maximum points
and is strictly concave, so the maximum point is unique.
At that point $Dv=0$ and
$D^2u=\alpha v^{\alpha-1}D^2v<0$.
A critical point of a differentiable concave function is a global
maximum, so $Dv\ne0$ on every level below its maximum. The
correspondence $\{u>t\}=\{v>t^{p_\alpha}\}$, the slab bound,
and the implicit function theorem show that, for every $0<t<M$,
$\Omega_t(u)$ has compact closure in $\Omega$ and smooth boundary.

The outward normal to a superlevel set of $v$ is $-Dv/|Dv|$.
For a tangent vector $T$, the second fundamental form is
\[
 \mathrm{II}_{\Omega_t(u)}(T,T)=\frac{-D^2v[T,T]}{|Dv|}.
\]
The tangential eigenvalues are positive by \cref{thm:main}.
Compactness of the unit tangent bundle of the fixed level gives
\[
 \min_{\substack{x\in\partial\Omega_t(u),\ T\in T_x\partial\Omega_t(u)\\|T|=1}}
\frac{-D^2v(x)[T,T]}{|Dv(x)|}>0,
\]
proving uniform convexity.
\end{proof}

\begin{remark}[Dependence of the estimates]
The interior estimate in \eqref{eq:interior-gap} is for fixed $\Omega$,
$\alpha$, and $K$. The global estimate in \eqref{eq:global-power-gap}
uses smoothness and uniform convexity of a fixed domain and a compact
interval of orders. These constants may degenerate as $\alpha\downarrow0$.
The curvature bounds for positive level sets may degenerate as
$t\downarrow0$.
Under the similarity in \eqref{eq:scaling}, the transformed function
scales by $r^{\alpha p_\alpha}=r$, so its
Hessian bounds scale by $r^{-1}$.
\end{remark}

\section{Poisson equations with power-concave forcing}\label{sec:poisson-proof}

Fix $0<\alpha<2$, $1\le q<\infty$, and set $m=\alpha+1/q$ and
$\gamma=1-1/q$. For smooth positive $f$ we have
\begin{equation}\label{eq:source-square}
 L_{\gamma,b,e} f
 =\frac{f^{1-q}}q(f^q)_{ee}
   -\frac{q-1}{q^2}f\left(b-q\frac{f_e}{f}\right)^2.
\end{equation}
Indeed the first term equals $f_{ee}+(q-1)f_e^2/f$, and the
$f_e^2/f$ terms cancel. Concavity of $f^q$ therefore gives
$L_{\gamma,b,e}f\le0$ for every $b,e$. At $q=1$ this simply reads
$f_{ee}\le0$, while \cref{thm:contact} still gives strict positivity
at a null direction.

\begin{proposition}\label{prop:poisson-smooth}
If $\Omega$ is bounded, smooth and uniformly convex, $f\in C^\infty(\overline{\Omega})$
is positive on $\overline{\Omega}$, and $f^q$ is concave, then the solution of
\eqref{eq:poisson} satisfies $D^2(u^{1/m})<0$ in $\Omega$.
\end{proposition}
\begin{proof}
Let $T=u_{\alpha,\Omega}$, $f_t=1-t+tf$, and $u_t=(1-t)T+tu$ for
$0\le t\le1$. By linearity,
\[
 P_\alpha u_t=f_t\quad\text{in }\Omega,\qquad u_t=0\quad\text{in }\Omega^c .
\]
We first verify the sign condition on $f_t$. Since $1/q\le1$,
$f=(f^q)^{1/q}$ is concave. Differentiation gives
\begin{align*}
 f_tD^2f_t+(q-1)Df_t\otimes Df_t
 =t(1-t)D^2f+t^2\{fD^2f+(q-1)Df\otimes Df\}\le0 .
\end{align*}
Multiplying by $qf_t^{q-2}>0$ gives $D^2(f_t^q)\le0$. Thus
\eqref{eq:source-square} also applies to $f_t$ for each $t\in[0,1]$.

For $s=\alpha/2$ the fixed-order boundary regularity theorem
\cite{Grubb} gives $u=\delta^s a$ with $a\in C^\infty(\overline{\Omega})$.
Comparison with $(\min_{\overline{\Omega}}f)T$ and \cref{lem:parameter}
give a positive lower bound for $a$. Hence
\[
 u_t^{1/m}=\delta^{s/m}\big((1-t)\psi_s+ta\big)^{1/m}.
\]
Here $0<s/m<1$ and the final factor has a common positive lower
bound and a uniform $C^2$ bound. Proposition~\ref{prop:boundary-neighborhood}
gives strict negativity in a fixed boundary collar. The set of
$t\in[0,1]$ for which $u_t^{1/m}$ is concave is closed by pointwise
continuity and contains $0$: $T^{1/m}=(T^{1/\alpha})^{\alpha/m}$ with
$0<\alpha/m<1$, so \cref{prop:smooth-optimal} applies. At a member
of the set, \eqref{eq:source-square} and \cref{thm:contact} exclude
all null directions. Continuity of the Hessians on the compact
interior complement of the collar makes the set relatively open.
Taking $t=1$ proves the proposition.
\end{proof}

\begin{proof}[Proof of the concavity assertions in \cref{thm:poisson}]
Lax--Milgram and \eqref{eq:poincare} give existence and uniqueness.
On a fixed $\Omega_j$, convolve $f^q$ with a nonnegative mollifier whose
support radius is less than half the distance of $\overline{\Omega_j}$ from
$\Omega^c$. Each translate is concave on a neighborhood of $\overline{\Omega_j}$,
so the convolution is concave there. Its $q$th root $f_{j,h}$ is
smooth and positive on $\overline{\Omega_j}$ and converges uniformly there
to $f$ as $h\downarrow0$ by local continuity. Writing $u_{j,h}$ for
the smooth-data solution, comparison gives
\[
 |u_{j,h}-u_j|\le\|f_{j,h}-f\|_{L^\infty(\Omega_j)}u_{\alpha,\Omega_j}.
\]
The corresponding pairwise bound for $u_{j,h}-u_{j,h'}$ and the
continuous representatives yield a uniform limit on $\Omega_j$. It agrees
almost everywhere with $u_j$, and its power is concave by
\cref{prop:poisson-smooth}. Now apply \cref{prop:energy-limit} with
$p=1/m$. The continuous representative on $\Omega$ is positive: on every
ball $B\Subset \Omega$ compare it with $(\min_{\overline B}f)u_{\alpha,B}$.
The upper bound $\|f\|_\infty u_{\alpha,\Omega}$ and \cref{prop:slab}
give continuity of its zero extension. If $f$ is smooth in the
interior, interior elliptic regularity gives $u\in C^\infty(\Omega)$.
Applying \cref{thm:contact} and \eqref{eq:source-square} directly on
$\Omega$ yields negative definiteness. The sharpness assertion follows below.
\end{proof}

\section{Optimality and the range of the source condition}\label{sec:examples}

\subsection{A common upper bound from thin frusta}

\begin{proposition}[Axial limit]\label{prop:thin}
Fix $n\ge2$ and $0<\alpha<2$, and write $x=(r,z)\in\R\times\R^{n-1}$. For $0<\varepsilon<1$
and $0\le\lambda\le1$, let $u_\varepsilon$ solve \eqref{eq:poisson} on
\[
 \Omega_\varepsilon=\{(r,z):1<r<4,\ |z|<\varepsilon r\},
 \qquad f(r,z)=r^\lambda .
\]
For each fixed $1<t<4$ there is the limit
\begin{equation}\label{eq:thin}
 \varepsilon^{-\alpha}u_\varepsilon(t,0)
 \longrightarrow C_{n,\alpha}\,t^{\alpha+\lambda},
 \qquad 0<C_{n,\alpha}<\infty.
\end{equation}
The constant is $C_{n,\alpha}=\gamma_{n-1,\alpha/2}$, with $\gamma_{n,s}$ as in \eqref{eq:ball}.
\end{proposition}
\begin{proof}
Let $X=(X^1,X')$ be the isotropic $\alpha$-stable process in $\R^n$
with characteristic exponent $|\xi|^\alpha$, started at $0$. For the
zero-exterior fractional Laplacian, the killed Green potential equals
the expected occupation integral of the forcing up to the first exit
\cite{BogdanEtAl}. On this bounded convex Lipschitz domain, the potential
represents the energy solution: the killed Dirichlet form is the
closure of \eqref{eq:energy} on $C_c^\infty(\Omega_\varepsilon)$, equal
to the zero-exterior space by \cref{lem:density}. To identify values at the specified axial points, let $H(x)$ be this
occupation expectation, extended by zero off the domain. It is bounded:
a jump longer than the diameter forces exit whenever the process is
still inside. For a compact interior set $K$ at distance $d_K>0$ from
the exterior, the Markov property at time $h$ gives
\[
 \sup_{x\in K}|H(x)-\EE[H(x+X_h)]|
 \le h\|f\|_\infty+
 \|H\|_\infty\,\mathbb P\!\left(\sup_{a\le h}|X_a|\ge d_K\right).
\]
The right side tends to zero by right continuity at $0$. The free stable
transition density is in $L^1$, so its convolution with $H$ is continuous.
Thus $H$ itself is continuous in the interior and its almost-everywhere
identification with the energy solution holds pointwise for the
continuous representative. Stable scaling, with space divided by $\varepsilon$ and time by
$\varepsilon^\alpha$, gives
\begin{equation}\label{eq:scaled-occupation}
 \varepsilon^{-\alpha}u_\varepsilon(t,0)
 =\EE\int_0^{\tau_{\varepsilon,t}}(t+\varepsilon X^1_a)^\lambda\dd a .
\end{equation}
Here $\tau_{\varepsilon,t}$ is the exit time from
$\{y:1<t+\varepsilon y_1<4,\ |y'|<t+\varepsilon y_1\}$; the integrand
is evaluated only before exit. Denote by $\sigma_h$ the first exit
of $X'$ from the open ball of radius $h$ centered at $0$.
Projection preserves the exponent $|\xi'|^\alpha$, so
$\EE\sigma_h=h^\alpha\EE\sigma_1$. At the origin of the unit ball in $\R^{n-1}$,
the exit-time representation and \eqref{eq:ball} give
$\EE\sigma_1=\gamma_{n-1,\alpha/2}>0$. This also gives
$\EE\sigma_4=4^\alpha\gamma_{n-1,\alpha/2}<\infty$.

For every $\varepsilon$, $\tau_{\varepsilon,t}\le\sigma_4$.
Fix $0<d<\min(t-1,4-t)$. Almost surely, the path $X^1$ is bounded
on the finite random interval $[0,\sigma_4]$. It follows that the event
$\varepsilon\sup_{a\le\sigma_4}|X^1_a|<d$ occurs for all sufficiently
small $\varepsilon$ on each such path. Up to $\sigma_4$ on this event,
the longitudinal coordinate stays between $t-d$ and $t+d$, inside
$(1,4)$. Comparison of the transverse radii gives
$\sigma_{t-d}\le\tau_{\varepsilon,t}\le\sigma_{t+d}$. Hence the
integral on the right of \eqref{eq:scaled-occupation}, before taking
expectations, lies between $(t-d)^\lambda\sigma_{t-d}$ and
$(t+d)^\lambda\sigma_{t+d}$. On every path the integral is bounded above by
$4^\lambda\sigma_4$. By this integrable bound and
$\EE\sigma_h=h^\alpha\EE\sigma_1$,
\[
 \begin{aligned}
 (t-d)^{\alpha+\lambda}\EE\sigma_1
 \le\liminf_{\varepsilon\downarrow0}
     \varepsilon^{-\alpha}u_\varepsilon(t,0)\le\limsup_{\varepsilon\downarrow0}
     \varepsilon^{-\alpha}u_\varepsilon(t,0)
 \le(t+d)^{\alpha+\lambda}\EE\sigma_1 .
 \end{aligned}
\]
Letting $d\downarrow0$ proves \eqref{eq:thin} with the stated constant.
\end{proof}

\begin{proof}[Proof of sharpness in \cref{thm:main,thm:poisson}]
For torsion take $\lambda=0$. For a prescribed finite $q\ge1$ take
$\lambda=1/q$, so $f^q=r$ is affine. If $p>1/(\alpha+\lambda)$,
the function $t\mapsto t^{p(\alpha+\lambda)}$ is strictly convex.
Choose any three equally spaced points in $(1,4)$. By \eqref{eq:thin}
their strict reverse midpoint inequality persists for
$(\varepsilon^{-\alpha}u_\varepsilon)^p$ when $\varepsilon$ is small.
It also holds for $u_\varepsilon^p$. Fix such a frustum and exhaust it
by the smooth uniformly convex domains of \cref{lem:exhaustion}.
If the solution on every member had concave $p$th power,
\cref{prop:energy-limit} would imply the same on the frustum, contrary
to the strict violation for its continuous solution. One member
therefore gives the desired example. The same datum $r^\lambda$
is smooth and strictly positive on its closure.
\end{proof}

\subsection{Failure of log-concavity for small \texorpdfstring{$q$}{q}}

\begin{proposition}\label{prop:small-q}
For each $n\ge2$ and $0<\alpha<2$ there are $q_0=q_0(n,\alpha)\in(0,1)$
and a single smooth positive datum $f$ on the closed unit ball $\overline B$
such that $f^q$ is concave for every $0<q\le q_0$, while the solution
of \eqref{eq:poisson} fails to be log-concave.
\end{proposition}
\begin{proof}
Set $f_k(x)=c_k(1-|x|^2/2)^k$ with $\int_B f_k\dd x=1$. Thus
$f_k^{1/k}$ is concave. Integration over $|x|<1/\sqrt k$ gives
$c_k\le C_n k^{n/2}$. On the complement of any neighborhood of $0$,
$f_k\to0$ uniformly; the measures $f_k\dd x$ converge to the unit
point mass at $0$. Write $G_B$ for the Dirichlet Green function.
For each fixed $x\ne0$ in $B$,
\[
 u_k(x)=\int_B G_B(x,y)f_k(y)\dd y\longrightarrow G_B(x,0).
\]
Indeed $G_B(x,\cdot)$ is continuous near $0$ and
$\int_B G_B(x,y)\dd y=u_{\alpha,B}(x)<\infty$, which controls the
complementary integral by the uniform decay of $f_k$ there.

Since $n>\alpha$, the ball formula \cite[Theorem~3.1]{Bucur} gives
$G_B(re,0)\sim c\,r^{\alpha-n}$ as $r\downarrow0$. For a unit vector $e$,
\[
 \lim_{r\downarrow0}
 \frac{G_B(2re,0)^2}{G_B(re,0)G_B(3re,0)}
 =(3/4)^{n-\alpha}<1 .
\]
Choose $0<r<1/3$ so that the Green function ratio is strictly less
than one. Keeping this $r$ fixed, take $k\ge2$ so large that
$u_k(2re)^2<u_k(re)u_k(3re)$. This contradicts the midpoint inequality
for $\log u_k$.
Take $q_0=1/k$. For $0<q\le q_0$, the function $f_k^q$ is the
increasing concave power $kq$ of $f_k^{1/k}$. Finally, any positive
concave power of $u_k$ would imply log-concavity by composition
with the logarithm.
\end{proof}

For fixed $n$ and $\alpha$, \cref{prop:small-q} rules out even
log-concavity when $0<q\le q_0(n,\alpha)$. These results leave open which
$q\in(q_0(n,\alpha),1)$ guarantee a positive concavity power for
all data in the corresponding class.

\appendix
\section{Parameter continuity of the normalized boundary quotient}\label{app:parameter}

We prove \cref{lem:parameter} on each interval $J=[s_0,1]$ with
$s_0>0$. After an exact order reduction, the weak equation takes the
form $Q_sh_s=g_s$ on the fixed space $\overline H^N(\Omega)$. The first
two steps prove continuity of $Q_s^{-1}$ and $g_s$ on $J$. The last
two steps recover $u_{2s,\Omega}/\delta^s$ from $h_s$ and estimate this
quotient from below at the boundary.

Here $\dot H^r(\overline{\Omega})$ means the ambient $H^r$ distributions
supported in $\overline{\Omega}$, while $\overline H^r(\Omega)$ denotes
restrictions to $\Omega$ with the quotient norm.
In local coordinates we use the Kohn--Nirenberg convention
\[
 \Op(a)f(x)=(2\pi)^{-n}\iint
 e^{i(x-y)\cdot\xi}a(x,\xi)f(y)\dd y\dd\xi,
\]
interpreted as an oscillatory integral. In symbol compositions we use
$D_x^\eta=i^{-|\eta|}\partial_x^\eta$.
The notation $S^d=S^d_{1,0}$
denotes the symbols satisfying
$|\partial_x^\beta\partial_\xi^\eta a(x,\xi)|
\leq C_{\beta,\eta}\langle\xi\rangle^{d-|\eta|}$
on compact coordinate sets. Classical symbols have, in addition,
an asymptotic expansion in homogeneous terms of degrees $d-j$.

\begin{proof}[Proof of \cref{lem:parameter}]
We use the support-preserving order reductions of
\cite[Lemma 1.2 and Theorem 1.3]{Grubb} and the fixed-order elliptic
regularity theorem in \cite[Theorem 4.4]{Grubb}. Three fixed-order
facts enter the proof. Reduction by orders $-s$ on both
sides turns a type-$s$ elliptic operator with factorization index $s$
into an operator of type and index zero. A solution of the reduced
problem with smooth data is smooth up to the boundary. The inverse
positive-side reduction recovers a function of the form $\delta^s$
times a smooth function.

\medskip
\noindent\emph{Step 1: A common family of exact order reductions.}
Fix $J=[s_0,1]$ with $s_0>0$, an integer $N>n/2+6$, a finite
boundary atlas, and partitions of unity. Take $M$ to be a flat torus
with a Euclidean coordinate patch containing a neighborhood of $\overline{\Omega}$.
Use its flat density for adjoints. The charts, cutoffs, density, and
Sobolev norms are independent of $s$.
Choose real smooth cutoffs $\chi,\eta$ with $\chi^2+\eta^2=1$,
$\chi=1$ near $\overline{\Omega}$, and $\chi$ supported in the patch. Set
\[
 \mathcal P_s=\chi(-\Delta_{\R^n})^s\chi+\eta(1-\Delta_M)^s\eta,
\]
where the first summand is transported through the patch and the second
uses the flat torus Fourier multiplier. Since $\eta=0$ near $\overline{\Omega}$,
\begin{equation}\label{eq:P-extension}
 r_{\Omega}\mathcal P_s e_{\Omega}=r_{\Omega}(-\Delta)^s e_{\Omega}.
\end{equation}
Here $e_{\Omega}$ denotes extension by zero and $r_{\Omega}$ restriction.
The first summand retains the Euclidean kernel off the diagonal. Replacing $|\xi|^{2s}$
at small frequencies by a smooth elliptic symbol leaves a smoothing
correction, which we retain. The smoothing kernel and each of its
derivatives depend continuously on $s\in J$, uniformly on compact
sets. Near $\xi=0$, the
differentiated integrands are bounded by powers of $|\xi|^{2s_0}$
times powers of $|\log|\xi||$; these bounds are locally integrable.
Consequently, $\mathcal P_s$ is a continuous variable-order
classical family, of order $2s$, type $s$, and factorization index $s$.
The same assertions hold at $s=1$: $\mathcal P_1$ agrees
with $-\Delta$ on functions supported in $\overline{\Omega}$ after
restriction to $\Omega$. The integer value of the factorization index
does not change the order-reduction construction.
For parameter estimates below, continuity of a variable-order
family means continuity of any prescribed finite collection of
normalized homogeneous coefficients and the corresponding finite
symbol remainders after fixed order shifts. Direct $s$-derivatives
of individual factors may carry $\log\langle\xi\rangle$;
we keep these terms until the opposite orders have been composed.

The positive-side order reduction can be chosen as a family
$\Lambda_s$ of order $s$ with an exact inverse $R_s$, both preserving
support in $\overline{\Omega}$. To construct the family for all $s\in J$,
retain the auxiliary large parameter $\zeta$ in Grubb's order reductions.
Patching the symbols of orders $s$ and $-s$ in the fixed charts gives
$\Lambda_{s,\zeta}$ and $R^0_{s,\zeta}$ such that
\begin{equation}\label{eq:reduction-errors}
 \Lambda_{s,\zeta}R^0_{s,\zeta}=I+E_{1,s,\zeta},
 \qquad
 R^0_{s,\zeta}\Lambda_{s,\zeta}=I+E_{2,s,\zeta}.
\end{equation}
We now estimate both errors before choosing $\zeta$.
For a symbol $a$ of order $d$, write
\[
 |a|_{d,k;\zeta}
 =\max_{|\beta|+|\eta|\leq k}\sup_{x,\xi}
 \langle\xi,\zeta\rangle^{-d+|\eta|}
 |\partial_x^\beta\partial_\xi^\eta a(x,\xi;\zeta)|,
 \qquad \langle\xi,\zeta\rangle=(1+|\xi|^2+\zeta^2)^{1/2}.
\]
Put $\rho=\langle\xi,\zeta\rangle$. Fix $r_b>0$ so small that in
$U=\{x\in M:\dist(x,\partial\Omega)<r_b\}$ the signed distance $r$,
positive in $\Omega$, and the nearest-point projection $\pi$ onto
$\partial\Omega$ are smooth. In $U$ use boundary normal coordinates
$x\mapsto(\kappa_j(\pi(x)),r(x))$, with $x_n=r$. For the order
reductions choose an auxiliary metric $g$ equal to
$\pi^*g_\partial+dr^2$ in $U$. On overlaps the changes of coordinates
are $(x',r)\mapsto(\varphi(x'),r)$: the normal
covector component and the tangential metric length are both preserved.
For $\zeta\geq1$, the regularized lengths in
\cite[(1.21)--(1.22)]{Grubb} can be taken to be
\[
 h_\zeta=(|\xi|_g^2+\zeta^2)^{1/2},\qquad
 \ell_\zeta=(|\xi'|_{g_\partial}^2+\zeta^2)^{1/2}.
\]
Use $\lambda^1_{+,\zeta}=i\xi_n+
\ell_\zeta\vartheta(\xi_n/(\kappa\ell_\zeta))$ in $U$,
where $\vartheta$ and $\kappa$ are fixed as in the plus-symbol
construction. With the branch in \cite[Theorem~1.3]{Grubb}, set
\[
 \log L_\zeta=\log h_\zeta+
      \theta(x_n)\log(\lambda^1_{+,\zeta}/h_\zeta).
\]
Take a fixed cutoff $\theta\in C_c^\infty((-r_b,r_b))$ equal to one
near $r=0$. All charts use the same $L_\zeta$ on the transition region;
where $\theta=0$, $L_\zeta=h_\zeta$.
The ratio $\lambda^1_{+,\zeta}/h_\zeta$ is nonvanishing in the
compactified angular variables; at the normal poles the term
containing $\vartheta$ extends smoothly by its rapid decay.
Since $h_\zeta\asymp\rho$, the angular estimates give
\begin{equation}\label{eq:base-parameter-bounds}
 \begin{aligned}
 \left|\partial_x^\beta\partial_\xi^\eta
       \log(\lambda^1_{+,\zeta}/h_\zeta)\right|
 &\leq C_{\beta,\eta}\rho^{-|\eta|},\\
 \left|\partial_x^\beta\partial_\xi^\eta\log h_\zeta\right|
 &\leq C_{\beta,\eta}\rho^{-|\eta|},
       \quad |\beta|+|\eta|\geq1.
 \end{aligned}
\end{equation}
The constants are independent of $\zeta\geq1$. In particular,
differentiating $\theta$ produces the bounded logarithm of
$\lambda^1_{+,\zeta}/h_\zeta$. Every derivative of positive total order of
$\log L_\zeta$ is bounded by $C_{\beta,\eta}\rho^{-|\eta|}$.

Use $a_s=L_\zeta^s$ and $b_s=L_\zeta^{-s}$ in $U$, and the
corresponding powers $h_\zeta^s$ and $h_\zeta^{-s}$ on $M\setminus U$.
For $|\eta|\geq1$, the chain rule factors every term in
$\partial_\xi^\eta a_s\,D_x^\eta b_s$ as $a_sb_s=1$ times a
polynomial in derivatives of $\log L_\zeta$. At least one factor
has a $\xi$ derivative. Consequently, for any fixed $\beta,\gamma$,
\begin{equation}\label{eq:paired-error-count}
 \bigl|\partial_x^\beta\partial_\xi^\gamma
   \partial_s^\ell
   (\partial_\xi^\eta a_s\,D_x^\eta b_s)\bigr|
 \leq C_{J,\beta,\gamma,\eta}
       \rho^{-|\eta|-|\gamma|},
 \qquad \ell=0,1 .
\end{equation}
The same bound holds with $a_s,b_s$ interchanged. Pairing the factors before differentiating in $s$ makes their
radial logarithms cancel.

Choose the fixed left and right chart cutoffs so that
$\sum_j\chi_j\widetilde\chi_j=1$. In each boundary patch both
cutoffs lie where $\theta=1$, so the plus symbols preserve support
in the closed half-space. In patches away from the boundary, both
cutoffs are on the same side of $\partial\Omega$. Thus both patched
operators preserve support in $\overline{\Omega}$.
For a change of coordinates $y=\Phi(x)$, the metric lengths and
the normal covector component give the exact identity
\[
 L_\zeta^{(y)}\bigl(\Phi(x),D\Phi(x)^{-T}\xi\bigr)
 =L_\zeta^{(x)}(x,\xi).
\]
The Jacobian factor in the coordinate change equals one on the
diagonal. Hence in either order of composition the leading
parameter term is $(\sum_j\chi_j\widetilde\chi_j)^2a_sb_s=1$.
Indeed, near the diagonal the transformed covector in the amplitude is
$A(x,y)^{-T}\xi$, where $A(x,y)=\int_0^1D\Phi(y+t(x-y))\,dt$.
Each spatial derivative falling on this covector produces a factor
$O(|\xi|)$ paired with a frequency derivative of the symbol.
Each nonleading term of the left-symbol expansion has at least one
additional frequency derivative and hence loses at least one order. Cutoff terms also
lose at least one order; for example,
$\partial_\xi a_s\,D_x\chi_j\,b_s$ and its $s$ derivative
are $O(\rho^{-1})$ by the same pairing as in
\eqref{eq:paired-error-count}. The fixed frequency cutoff used
in Step 2 to display homogeneous coefficients does not enter
the construction of these operators.

Suppose that the supports of the cutoffs in the $x$- and $y$-variables
are at distance at least $\varepsilon>0$. If $K_{s,\zeta}$ is the kernel of one
factor of order $d_s$, where $|d_s|\leq1$, integration by parts
$N_0>n+1+|\beta|+|\gamma|$ times gives, for $\ell=0,1$,
\begin{equation}\label{eq:separated-parameter-kernel}
 |\partial_x^\beta\partial_y^\gamma
       \partial_s^\ell K_{s,\zeta}(x,y)|
 \leq C_{\varepsilon,J,\beta,\gamma,N_0}
 \zeta^{n+d_s+|\beta|+|\gamma|-N_0}(1+\log\zeta).
\end{equation}
Put $p=|\beta|+|\gamma|$. The integral of the absolute value after
integration by parts is bounded by
$C\int_{\R^n}\rho^{d_s+p-N_0}(1+\log\rho)\,\mathrm d\xi$.
Changing variables $\xi=\zeta u$ gives \eqref{eq:separated-parameter-kernel}.
The logarithm covers differentiation of a single factor of order $\pm s$. Since $N_0$ is arbitrary, the bound is
$O(\zeta^{-B})$ in any prescribed finite kernel norm and for
any $B>0$. Insert a fixed middle cutoff before composing two
factors. We treat terms for which the two supports are not separated
by the local symbol calculation. Terms with separated supports
retain any prescribed decay $O(\zeta^{-B})$: first fix $B$ and the
required Sobolev or kernel norms, and count in $p$ all derivatives
needed on the separated kernel before composition. Let $d\geq0$ bound the other
factor's polynomial loss in these norms, increasing $d$ to absorb its
possible logarithm. Taking $N_0>n+1+p+B+d+1$ in
\eqref{eq:separated-parameter-kernel} gives $O(\zeta^{-B-d})$
before composition. This also applies when one factor is differentiated in $s$.

We give the finite remainder estimate also used in Step~2. Let
$a_s,b_s$ be localized symbols of orders $d_s,e_s$ in a compact real
interval, with uniform symbol estimates relative to $\rho$ and at most
one additional factor $1+\log\rho$ after one $s$ derivative.
For an integer $H\ge1$, let $r_H$ be the remainder after the terms with
$|\sigma|<H$ in their left-symbol product. For $\ell=0,1$,
\[
 |\partial_x^\beta\partial_\xi^\eta\partial_s^\ell r_H|
 \le C_{J,H,\beta,\eta}\,
 \rho^{d_s+e_s-H-|\eta|}(1+\log\rho)^\ell .
\]
To see this, expand $a_s(x,\xi+\omega)$ about $\xi$ in the oscillatory
product formula. In the integral remainder, integration by parts in $y$
pairs $\partial_\xi^\sigma a_s(x,\xi+t\omega)$ with
$D_x^\sigma b_s(x+y,\xi)$, where $|\sigma|=H$ and $0\le t\le1$.
Peetre's inequality bounds the shifted weight raised to any occurring
power $d$ by $C_d\rho^d\langle\omega\rangle^{|d|}$; its logarithm
is bounded by $C+\log\rho+\log\langle\omega\rangle$. The localized
$y$ integration is over a bounded set. Further integrations by parts
in $y$ make the $\omega$ integrand absolutely integrable, with the
number of derivatives uniform in $s$ and $\zeta$. Each additional
frequency derivative, on either factor, lowers the order by one.
The same Taylor estimate applies to the localized coordinate and adjoint
amplitudes, using the covector derivative count above.

In either product in \eqref{eq:reduction-errors}, the leading joint
symbol is $1$. The remaining finite terms satisfy
\eqref{eq:paired-error-count}, including the cutoff and coordinate
terms: their radial powers cancel before differentiation in $s$.
With $d_s+e_s=0$ and $H\ge2$ the remainder can absorb its logarithm
at order $-1$. Write $e_{i,s,\zeta}$ for the diagonal local symbol of
$E_{i,s,\zeta}$. For each nonnegative integer $k$ we obtain
\begin{equation}\label{eq:error-seminorms}
 \sup_{s\in J}\bigl(|e_{i,s,\zeta}|_{-1,k;\zeta}
       +|\partial_s e_{i,s,\zeta}|_{-1,k;\zeta}\bigr)\leq C_{J,k},
 \qquad i=1,2.
\end{equation}
The complementary smooth kernels obey
\eqref{eq:separated-parameter-kernel} separately. In particular
their contribution to either operator error is
$O(\zeta^{-B})$ in every fixed Sobolev norm after $B$ is chosen
large enough.

For an ordinary symbol of order zero, put
\[
 p_k^{(0)}(e)=
 \max_{|\beta|+|\eta|\leq k}\sup_{x,\xi}
 \langle\xi\rangle^{|\eta|}
 |\partial_x^\beta\partial_\xi^\eta e(x,\xi)|.
\]
Since $\langle\xi\rangle\leq\langle\xi,\zeta\rangle$,
\eqref{eq:error-seminorms} implies
\[
 \langle\xi\rangle^{|\eta|}
 |\partial_x^\beta\partial_\xi^\eta e_{i,s,\zeta}|
 \leq C_{J,k}\langle\xi\rangle^{|\eta|}
             \langle\xi,\zeta\rangle^{-1-|\eta|}
 \leq C_{J,k}(1+\zeta^2)^{-1/2}.
\]
The same estimate holds with $\partial_s e_{i,s,\zeta}$ in place
of $e_{i,s,\zeta}$. Thus, uniformly for $s\in J$,
\[
 p_k^{(0)}(e_{i,s,\zeta})
 +p_k^{(0)}(\partial_s e_{i,s,\zeta})
 \leq \frac{C_{J,k}}{1+\zeta}.
\]
For each fixed real $r$, the norm of an order-zero operator on
$H^r$ is bounded by finitely many ordinary symbol seminorms.
The separated-support kernels satisfy the same decay bound with
any prescribed finite number of kernel derivatives. Applying these
estimates in the fixed atlas gives
\begin{equation}\label{eq:error-Sobolev}
 \sup_{s\in J}\left(
 \|E_{i,s,\zeta}\|_{H^r(M)\to H^r(M)}+
 \|\partial_s E_{i,s,\zeta}\|_{H^r(M)\to H^r(M)}\right)
 \leq\frac{C_{J,r}}{1+\zeta}.
\end{equation}
Likewise,
$\langle\xi\rangle^{1+|\eta|}
\langle\xi,\zeta\rangle^{-1-|\eta|}\leq1$,
so \eqref{eq:error-seminorms} bounds the ordinary $S^{-1}$
seminorms uniformly. Hence $E_{i,s,\zeta}$ and its parameter
derivative are uniformly bounded from $H^r$ to $H^{r+1}$.
The bounds on the parameter derivatives give norm continuity in
both operator norms.
For any prescribed finite set of Sobolev indices, one can choose a
single $\zeta$ so that the norms of $E_{i,s,\zeta}$ in
\eqref{eq:error-Sobolev} are below $1/2$. In particular, choose
such a $\zeta$ for $r=0$ and keep it fixed. Both errors
preserve support in $\overline{\Omega}$. Thus
\begin{equation}\label{eq:true-inverse}
 R_s=R^0_{s,\zeta}(I+E_{1,s,\zeta})^{-1}
     =(I+E_{2,s,\zeta})^{-1}R^0_{s,\zeta}
\end{equation}
is the exact inverse of $\Lambda_s=\Lambda_{s,\zeta}$, initially
on the supported Sobolev pair
$\dot H^s(\overline{\Omega})\leftrightarrow\dot H^0(\overline{\Omega})$:
$\Lambda_sR_s=I$ on $\dot H^0$ and $R_s\Lambda_s=I$ on
$\dot H^s$. The same formulas extend to
$\dot H^r(\overline{\Omega})\leftrightarrow\dot H^{r-s}(\overline{\Omega})$
for each fixed $r$. Both operators preserve the indicated support.
The two formulas agree because they give, respectively, a right
and a left inverse. On a curved domain,
the patched operator $R^0_{s,\zeta}$ need not itself be an inverse;
the factors in \eqref{eq:true-inverse} correct the composition errors.

For either error operator $E_s$, write $C_s=(I+E_s)^{-1}$. The
Neumann series gives
$\sup_J\|C_s\|_{L^2\to L^2}\leq2$, and
\[
 C_s-C_t=-C_s(E_s-E_t)C_t.
\]
The equation $v=f-E_sv$ and the one-derivative gain of $E_s$
bound $C_s$ on each positive integer Sobolev space by induction.
Applying the same argument to the adjoint and using duality
gives the negative indices; interpolation gives the intermediate ones.
All constants are uniform on $J$. The resolvent identity therefore
proves norm continuity on each of these fixed spaces. For every
positive integer $L$,
\begin{equation}\label{eq:finite-inverse}
 C_s=\sum_{j=0}^{L-1}(-E_s)^j+(-E_s)^LC_s,
 \qquad
 (-E_s)^LC_s:H^r(M)\longrightarrow H^{r+L}(M).
\end{equation}
The last mapping, and the corresponding mapping for its adjoint,
are bounded uniformly and norm-continuous in $s$ for every fixed
$r,L$. This is an \emph{operator} remainder estimate; it does not assert
that $(-E_s)^LC_s$ has an $S^{-L}$ full symbol.
For a prescribed $C^k$ kernel norm, take
$a>k+n/2$ and $L>a+k+n/2$. The map
$y\mapsto\partial_y^\gamma\delta_y$ is continuous into
$H^{-a}(M)$ for $|\gamma|\leq k$, while
$H^{L-a}(M)\hookrightarrow C^k(M)$. Applied to the remainder,
these facts give joint $C^k$ bounds and norm continuity of its
kernel. The same choice with a larger $L$ controls all finite
compositions used below. For each such choice of $L$ we use only the prescribed finite kernel
regularity of the remainder.
Support preservation follows from the Neumann series on $L^2$ and
then from the Sobolev extensions.

In particular,
\begin{equation}\label{eq:R-energy}
 R_s:e_{\Omega}L^2(\Omega)\longrightarrow\V_s(\Omega)
 \quad\text{is an isomorphism.}
\end{equation}
Indeed $\V_s(\Omega)=\dot H^s(\overline{\Omega})$ for this smooth $\Omega$.
The fixed atlas, fixed $\zeta$, and the normalized symbol bounds
for the two order reductions yield, on $J$,
\[
 c_J\|h\|_{L^2(\Omega)}
 \leq\|R_se_{\Omega}h\|_{H^s(\R^n)}
 \leq C_J\|h\|_{L^2(\Omega)}.
\]
The lower bound follows by applying $\Lambda_s$ to $R_se_{\Omega}h$;
the upper one follows from the exact inverse and its uniform
Neumann and Sobolev bounds. At $s=1$ this is the usual identification
with zero extensions of $H_0^1(\Omega)$.

\medskip
\noindent\emph{Step 2: Reduction to a fixed Sobolev space.}
Let $X=\overline H^N(\Omega)$, where $N$ was fixed in Step~1. Define
\begin{equation}\label{eq:Qs}
 Q_s=r_{\Omega} R_s^*\mathcal P_s R_s e_{\Omega},
 \qquad g_s=r_{\Omega} R_s^*e_{\Omega}1.
\end{equation}
The principal reduced symbol of $Q_s$ has order zero and
factorization index zero. The finite decomposition below establishes its
type-zero mapping and regularity on $X$ without assigning a
classical full symbol to the remainder of an exact inverse.

We claim that
\begin{equation}\label{eq:Q-continuity}
 s\longmapsto Q_s\in\mathcal L(X,X),\qquad
 s\longmapsto g_s\in X
 \quad\text{are continuous on }J.
\end{equation}
We first prove that $Q_s$ depends continuously on $s$ in operator norm.

\smallskip\noindent\emph{A seminorm estimate for type-zero operators.}
For a localized classical symbol $q$ of order zero, fix a frequency
cutoff $\omega_0$ that vanishes for $|\xi|\leq1$ and equals one for
$|\xi|\geq2$, and write
\[
 q=\sum_{j=0}^{L-1}\omega_0 q_{-j}+q^{[L]},\qquad
 q^{[L]}\in S^{-L}.
\]
The homogeneous terms are specified on $|\xi|=1$. A finite symbol
seminorm is
\begin{equation}\label{eq:finite-symbol-norm}
 \mathfrak p_{k,L}(q)
 :=\sum_{j=0}^{L-1}\|q_{-j}\|_{C^k(x,\xi/|\xi|)}
       +|q^{[L]}|_{-L,k;0}.
\end{equation}
Sum these quantities over the fixed atlas and add the $C^k$ norms
of the smooth kernels outside the localized diagonal. We use the
Fr\'echet topology generated by these seminorms for all $k,L$,
together with all finite smooth-kernel norms. For operators
of type zero the homogeneous coefficients satisfy the boundary
transmission relations. They form a closed linear subspace of
this topology.

The fixed-order transmission mapping theorem
\cite[Theorem 4.2]{Grubb}, with order and type both zero, implies
the following finite-seminorm estimate: for some integers $k,L$
depending only on $N$ and the fixed charts,
\begin{equation}\label{eq:truncated-finite-estimate}
 \|r_{\Omega}\Op(q)e_{\Omega}\|_{X\to X}
 \leq C_N\mathfrak p_{k,L}(q).
\end{equation}
Here and below the right side includes the smooth kernels just
specified. A finite seminorm suffices because truncation defines a
linear map from the Fr\'echet space of classical type-zero
operators to $\mathcal L(X,X)$. Its graph is closed: convergence
of the symbols and smooth kernels implies convergence after
application to $e_{\Omega}f$ in distributions, for every
$f\in C^\infty(\overline{\Omega})$, whereas convergence in operator norm
has the same limit on these functions. Density identifies the two
operators. The closed graph theorem makes this linear map continuous,
so its norm is bounded by finitely many defining seminorms. Increasing
$k,L$ puts them in the form \eqref{eq:truncated-finite-estimate}.
Estimate \eqref{eq:truncated-finite-estimate} applies directly to
the truncated operator and does not require $e_{\Omega}:X\to H^N(M)$ to
be bounded.

\smallskip\noindent\emph{The finite classical part.}
We separate the finite classical part, to which the symbol estimate
applies, from the remainder of the exact inverse. Fix the
$\zeta$ selected in Step 1 and abbreviate
\[
 E_s=E_{1,s,\zeta},\qquad C_s=(I+E_s)^{-1},\qquad
 A_s=(R^0_{s,\zeta})^*\mathcal P_sR^0_{s,\zeta}.
\]
Since $R_s=R^0_{s,\zeta}C_s$, the following identity is exact:
\begin{equation}\label{eq:Q-exact-factors}
 Q_s=r_{\Omega} C_s^*A_sC_s e_{\Omega}.
\end{equation}
The uncorrected $A_s$ is a classical operator of order and type
zero. Relative to $\Omega$, the plus operator $R^0_{s,\zeta}$ has
order and type $-s$, its adjoint has order $-s$ and type zero,
and $\mathcal P_s$ has order $2s$ and type $s$.
Thus the composition has type and order zero, with
smooth off-diagonal kernels included. Its scalar principal symbol, restricted to the boundary, is
\[
 a_{s,0}(x,\xi)=
  |r^0_{s,-s}(x,\xi)|^2p_{s,2s}(x,\xi)>0,
 \quad \xi\ne0,
\]
where $p_{s,2s}$ is the positive principal symbol of the
fractional Laplacian. The symbol has a real logarithm, and its
values at the two normal poles coincide by the type-zero transmission
relation. Hence its factorization index is zero, including at $s=1$;
the same logarithm supplies the root condition in dimension two.

Write $a_{s,-j}$ for the homogeneous symbol coefficient of
$A_s$ of degree $-j$. The degree is fixed: a typical term,
including any derivatives in the finite composition and adjoint
formulas, has the three degree contributions
$-s-i$, $2s-k$, and $-s-\ell$, plus a fixed negative integer
from $\xi$ derivatives. Their $s$ derivatives carry radial
logarithms with coefficients $-1,2,-1$, so the radial logarithm
vanishes after forming the whole term. More explicitly, write
$\xi=R\omega$, $|\omega|=1$, at high frequency. For the reduction
symbols, Taylor expansion in $\zeta/R$ gives the angular coefficients;
at the normal poles the term involving $\vartheta$ is flat. These
coefficients and their $s$ derivatives are bounded in each prescribed
$C^k$ norm. To estimate the remainder in $S^{-L}$, expand through
all order losses $<H$, with $H\ge L+2$, in the factors, adjoints and
products. The displayed terms of degrees $-L$ through $-(H-1)$
already satisfy the $S^{-L}$ bounds after differentiation in $s$.
By the finite remainder estimate of Step~1, the omitted terms and their
first $s$ derivatives, after $\partial_x^\beta\partial_\xi^\eta$,
are bounded by
\[
 C_{J,k,H,\zeta}\langle\xi\rangle^{-H-|\eta|}
                         (1+\log\langle\xi\rangle),
 \qquad |\beta|+|\eta|\le k .
\]
This also bounds them in the required $S^{-L}$ seminorms.
The low-frequency smoothing correction of $\mathcal P_s$
and its $s$ derivative have the required finite kernel norms
by Step 1. Consequently
\begin{equation}\label{eq:uncorrected-symbol-continuity}
 \mathfrak p_{k,L}(A_s-A_t)\leq C_{J,k,L}|s-t|,
 \qquad \sup_{s\in J}\mathfrak p_{k,L}(A_s)<\infty,
\end{equation}
for every fixed $k,L$; here $\mathfrak p$ includes the
off-diagonal kernels as specified above.

The boundary transmission relation is also checked coefficient
by coefficient. With the inward normal covector $\nu$, an order-zero,
type-zero coefficient of degree $-j$ satisfies
\begin{equation}\label{eq:reduced-transmission}
 \partial_x^\beta\partial_\xi^\eta
 a_{s,-j}(x',0,-\nu)
 =(-1)^{j+|\eta|}
 \partial_x^\beta\partial_\xi^\eta
 a_{s,-j}(x',0,\nu).
\end{equation}
This is the product of the type-zero relation for
$(R^0_{s,\zeta})^*$, the type-$s$ relation for
$\mathcal P_s$, and the type-$(-s)$ relation for
$R^0_{s,\zeta}$; composition and coordinate changes preserve
the relation. In particular its sign is independent of $s$,
so differences and first $s$ derivatives satisfy it as well. Any
prescribed finite boundary jets are therefore controlled by the
corresponding spatial and angular seminorms in \eqref{eq:finite-symbol-norm}.

For an arbitrary positive integer $L_*$ put
\[
 T_{L_*,s}=\sum_{j=0}^{L_*-1}(-E_s)^j,\qquad
 K_{L_*,s}=(-E_s)^{L_*}C_s,\qquad C_s=T_{L_*,s}+K_{L_*,s}.
\]
Here $L_*$ is the number of terms retained in the expansion.
The error $E_s=\Lambda_sR^0_{s,\zeta}-I$ has order at most $-1$.
We use the type-zero transmission relations with nominal order zero:
the degree-zero coefficient vanishes, and the next coefficient has degree $-1$.
Apply the finite composition argument for
\eqref{eq:uncorrected-symbol-continuity} to this product with
$\zeta$ fixed. The orders $s$ and $-s$ cancel the radial
logarithm in every differentiated homogeneous term. Expanding
two orders beyond the required remainder absorbs any logarithm
there, and \eqref{eq:separated-parameter-kernel} controls the
separated kernels. Thus, for every fixed $k,L$,
\[
 \mathfrak p_{k,L}(E_s-E_t)\leq C_{J,k,L}|s-t|,
 \qquad \sup_{s\in J}\mathfrak p_{k,L}(E_s)<\infty .
\]
Adjoints and finite products preserve this classical continuity
and the type-zero transmission relations. Hence
\[
 F_{L_*,s}=T_{L_*,s}^*A_sT_{L_*,s}
\]
is of order and type zero and, for every fixed $k,L$,
\begin{equation}\label{eq:finite-reduced-continuity}
 \mathfrak p_{k,L}(F_{L_*,s}-F_{L_*,t})\longrightarrow0
 \quad(s\to t),\qquad
 \sup_{s\in J}\mathfrak p_{k,L}(F_{L_*,s})<\infty.
\end{equation}
The relations \eqref{eq:reduced-transmission} hold for its
coefficients and their differences. Therefore
\eqref{eq:truncated-finite-estimate} proves continuity and a
uniform $X\to X$ bound for $r_{\Omega}F_{L_*,s}e_{\Omega}$.

\smallskip\noindent\emph{The exact-inverse remainder.}
The remaining terms must be estimated as operators. Direct
expansion of \eqref{eq:Q-exact-factors} gives
\begin{align}
 Q_s&=r_{\Omega}F_{L_*,s}e_{\Omega}+\mathcal K_{L_*,s},\label{eq:Q-finite-split}\\
 \mathcal K_{L_*,s}
 &=r_{\Omega}\bigl(K_{L_*,s}^*A_sT_{L_*,s}
       +T_{L_*,s}^*A_sK_{L_*,s}
       +K_{L_*,s}^*A_sK_{L_*,s}\bigr)e_{\Omega}.
 \nonumber
\end{align}
For every fixed real $r$, \eqref{eq:finite-inverse} and its
adjoint imply that $K_{L_*,s}$ and $K_{L_*,s}^*$ map $H^r(M)$
to $H^{r+L_*}(M)$ uniformly and continuously in norm.
The finite estimates for $A_s$ and $T_{L_*,s}$ give norm continuity
on each fixed $H^r(M)$. Since $e_{\Omega}$ is bounded on $L^2$,
for $L_*\geq N$ the three terms in $\mathcal K_{L_*,s}$ are
norm-continuous as maps from $L^2(\Omega)$ to $\overline H^N(\Omega)$.
In the second and third terms, the rightmost $K_{L_*,s}$ maps $L^2(M)$
to $H^{L_*}(M)$ before the remaining factors act. In the first term,
$A_sT_{L_*,s}$ acts on $L^2(M)$ and $K_{L_*,s}^*$ then maps into $H^{L_*}(M)$.
Since $L_*\geq N$, restriction gives the required $\overline H^N(\Omega)$
bound in all three cases. Combining these estimates with the continuity
of the finite part, we obtain
\begin{equation}\label{eq:Q-operator-continuity}
 \|Q_s-Q_t\|_{\mathcal L(X,X)}\longrightarrow0,
 \qquad \sup_{s\in J}\|Q_s\|_{\mathcal L(X,X)}<\infty.
\end{equation}
For fixed-order elliptic regularity we use the classical part
$F_{L_*,s}$, which has the same principal symbol as $A_s$.

To treat $g_s$, choose a smooth ambient function $F$ equal to $1$
near $\overline{\Omega}$. Since $R_s$ preserves support in $\overline{\Omega}$, its
adjoint preserves distributions supported in the complement of $\Omega$.
Thus $r_{\Omega} R_s^*(F-e_{\Omega}1)=0$, and, exactly,
\[
 g_s=r_{\Omega} C_s^*(R^0_{s,\zeta})^*F.
\]
The adjoints $C_s^*$ are norm-continuous on $H^N(M)$ by Step 1.
Differentiating the symbol of $(R^0_{s,\zeta})^*$ with respect to $s$
introduces a logarithmic factor. Since $F\in H^{N+2}(M)$, the two
additional derivatives control this factor in the $H^N(M)$ estimate.
It follows that
$s\mapsto (R^0_{s,\zeta})^*F$ is continuous in $H^N(M)$. Restriction
to $\Omega$ proves the second assertion of \eqref{eq:Q-continuity};
the first was established in \eqref{eq:Q-operator-continuity}.

\smallskip\noindent\emph{Coercivity and inverse continuity.}
For a fixed $s$, the quadratic form of $Q_s$ on $L^2(\Omega)$ is
\begin{equation}\label{eq:Qs-coercive}
 (Q_sv,v)_{L^2(\Omega)}
 =\E_{2s}(R_se_{\Omega}v,R_se_{\Omega}v)
 \geq c_s\|v\|_{L^2(\Omega)}^2.
\end{equation}
For $s<1$, the equality follows from \eqref{eq:P-extension}
by density of $C_c^\infty(\Omega)$ in $\dot H^s(\overline{\Omega})$.
Here $\Omega$ need not be convex: the short-time flow of a smooth inward
vector field moves $\overline{\Omega}$ into $\Omega$. Transport by this flow
converges strongly to the identity in ambient $H^s$, first on smooth
functions and then by density and uniform boundedness of the pullbacks.
Mollification inside the resulting positive distance from $\Omega^c$ gives
the required approximation, also at $s=1/2$. The lower bound follows from \eqref{eq:R-energy} and
\eqref{eq:poincare} at that fixed order.
At $s=1$, the same identity has a direct classical proof. If
$z=R_1e_{\Omega}v\in\V_1(\Omega)$, then
\begin{equation}\label{eq:endpoint-reduced-energy}
 (Q_1v,v)_{L^2(\Omega)}
 =\int_{\Omega}|Dz|^2\dd x
 \geq C_{\Omega}^{-1}\|z\|_{H^1(\R^n)}^2
 \geq c_1\|v\|_{L^2(\Omega)}^2.
\end{equation}
The equality follows by density from the classical Dirichlet
form. The first inequality is Poincar\'e's inequality; the
second follows from the isomorphism
\eqref{eq:R-energy} at $s=1$.
In particular, the reduced endpoint equation imposes the usual
zero Dirichlet condition. This argument does not take a limit of
the exterior-tail lower bound in \eqref{eq:poincare}, whose
coercivity constant would degenerate. The ambient order-zero bound gives boundedness on $L^2(\Omega)$.
Polarizing the energy identity gives self-adjointness. Together with
coercivity, these properties make $Q_s$ invertible on $L^2(\Omega)$
for every $s\in J$. For $g\in X$, its $L^2$ solution $h$ satisfies
$r_{\Omega}F_{L_*,s}e_{\Omega}h=g-\mathcal K_{L_*,s}h\in X$ for $L_*\geq N$.
Since $e_{\Omega}h\in L^2(M)$ has Sobolev index $0>-1/2$, fixed-order
elliptic regularity \cite[Theorem~4.4]{Grubb} applies to the classical
operator $F_{L_*,s}$ of type and index zero and gives $h\in X$. Therefore
$Q_s:X\to X$ is an isomorphism, by the bounded inverse theorem.

Fix $s_*\in J$. By \eqref{eq:Q-continuity}, when $s$ is sufficiently
close to $s_*$,
\[
 \|Q_{s_*}^{-1}(Q_s-Q_{s_*})\|_{\mathcal L(X)}<\tfrac12.
\]
It follows that $Q_s^{-1}$ is norm-continuous on this neighborhood and
$\|Q_s^{-1}\|_{\mathcal L(X)}\leq2\|Q_{s_*}^{-1}\|_{\mathcal L(X)}$.
A finite cover of $J$ gives uniform bounds. Consequently,
\begin{equation}\label{eq:v-continuity}
 h_s=Q_s^{-1}g_s\quad\text{depends continuously on }s\text{ in }X,
 \qquad U_s=R_se_{\Omega}h_s.
\end{equation}
The second identity is the weak equation conjugated by the exact
reductions and follows from uniqueness in \eqref{eq:weak}.
At $s=1$, uniqueness for \eqref{eq:classical-energy} identifies
$U_1$ with the classical torsion function. In particular, the
continuity and inverse bounds just obtained include this endpoint.

\medskip
\noindent\emph{Step 3: Continuity of the boundary quotient.}
We prove that $s\mapsto B_s$ is continuous in
$\mathcal L(X,C^2(\overline{\Omega}))$, where
\begin{equation}\label{eq:B-continuity}
 B_s:=\delta^{-s}r_{\Omega}R_se_{\Omega}:
 X\longrightarrow C^2(\overline{\Omega}).
\end{equation}
\smallskip\noindent\emph{The flat quotient formula.}
The main point is the boundary-chart estimate. Use normal coordinates
$(x',r)$ with $r=\delta$. Write
$\R^n_+=\{(x',r):r>0\}$; $r_+$ denotes restriction to this half-space
and $e_+$ denotes extension from it by zero.
Set $\langle D'\rangle=(1-\Delta_{x'})^{1/2}$, the tangential
multiplier with symbol $\langle\xi'\rangle$.
For $\mu\in\R$, the elementary positive-side operator $\Xi_+^\mu$
has symbol $(\langle\xi'\rangle+i\xi_n)^\mu$, with the branch
positive when $\xi_n=0$.
The Laplace--Gamma identity gives the normal convolution kernel,
in the sense of distributions,
\[
 \frac1{2\pi}\int_{\R} e^{ir\xi_n}(a+i\xi_n)^{-s}\dd\xi_n
 =\mathbf1_{\{r>0\}}e^{-ar}\frac{r^{s-1}}{\Gamma(s)},
 \qquad a=\langle\xi'\rangle.
\]
For smooth $v$ on the half-space, substituting $r'=rt$ in the
normal convolution gives
\begin{equation}\label{eq:normal-kernel}
 r^{-s}\Xi_+^{-s}e_+v(x',r)
 =\frac1{\Gamma(s)}\int_0^1 t^{s-1}
 e^{-rt\langle D'\rangle}v(x',r(1-t))\dd t,
 \qquad r>0.
\end{equation}
The right-hand side extends continuously to $r=0$, with value
$v(x',0)/\Gamma(1+s)$, and defines the boundary value of the quotient.
For $j\leq2$, its $j$th normal derivative is a sum of the terms
\begin{equation}\label{eq:normal-derivatives}
 \frac{\binom j\ell}{\Gamma(s)}\int_0^1
 t^{s-1}(-t\langle D'\rangle)^\ell
 e^{-rt\langle D'\rangle}(1-t)^{j-\ell}
 \partial_r^{j-\ell}v(x',r(1-t))\dd t,
 \quad 0\leq\ell\leq j.
\end{equation}
Tangential derivatives commute with the tangential semigroup.
For completeness, choose an integer $k_0>(n-1)/2$ with
$k_0+3<N$. The $\overline H^N$ norm controls
\[
 \sup_{r\geq0}
 \|\partial_r^j v(\cdot,r)\|_{H^{k_0+2-j}(\R^{n-1})}
 \leq C\|v\|_{\overline H^N(\R^n_+)},\qquad 0\leq j\leq2,
\]
by a bounded Sobolev extension and the one-dimensional trace
estimate. The semigroup $e^{-rt\langle D'\rangle}$ is a contraction
on each tangential Sobolev space. In
\eqref{eq:normal-derivatives}, at most two derivatives are used in
total. Tangential Sobolev embedding therefore bounds each such
derivative uniformly by $C_J\|v\|_{\overline H^N}$.
Dominated convergence also gives continuity at $r=0$.
Writing $\mathcal B_s$ for the operator on the right of
\eqref{eq:normal-kernel}, the mean value theorem and
\[
 \int_0^1t^{s_0-1}(1+|\log t|)\dd t<\infty
\]
give the quantitative bounds
\begin{equation}\label{eq:flat-quotient-continuity}
 \sup_{s\in J}\|\mathcal B_s\|_{\overline H^N\to C^2}\leq C_J,
 \qquad
 \|\mathcal B_s-\mathcal B_t\|_{\overline H^N\to C^2}
       \leq C_J|s-t|.
\end{equation}
The bounds for $1/\Gamma(s)$ and its derivative are uniform on $J$.
Thus the flat formula includes $s=1$ without a limiting singularity.

\smallskip\noindent\emph{The flat formula in boundary coordinates.}
Let $\kappa_j$ be fixed normal coordinates with $r=\delta$, and choose
$\chi_j$ compactly supported in that chart. These cutoffs, together
with one interior cutoff, form a partition of unity near
$\overline{\Omega}$. Let $Z_jv=(\chi_jv)\circ\kappa_j^{-1}$,
extended by zero outside the chart. For $h\in X$, put
\[
 z_{j,s}(h)=Z_j R_se_{\Omega}h
\]
and define
\begin{equation}\label{eq:local-reduced-operator}
 T_{j,s}h=r_+\Xi_+^s z_{j,s}(h).
\end{equation}
We claim that $T_{j,s}:X\to\overline H^N(\R^n_+)$ is bounded
uniformly and norm-continuous on $J$.

To prove this claim, insert a classical flat positive-side reduction
$\Lambda_{+,\mathrm{flat}}^s$ and put
\[
 C_{j,s}h=r_+\Lambda_{+,\mathrm{flat}}^s z_{j,s}(h),\qquad
 Y_s=\Xi_+^s(\Lambda_{+,\mathrm{flat}}^s)^{-1}.
\]
Choose $\varphi_j$ compactly supported in the chart and equal to one
near $\kappa_j(\supp\chi_j)$. To estimate $\varphi_j C_{j,s}$,
write $R_s=R^0_{s,\zeta}C_s$ and set
$B_{j,s}=\varphi_j\Lambda_{+,\mathrm{flat}}^s Z_jR^0_{s,\zeta}$.
In the coordinates on $M$ obtained by pulling back the $x$-variable,
the diagonal part of $B_{j,s}$ is classical of order and type zero:
the orders $s$ and $-s$ cancel. The finite symbol estimates follow
as for $A_s$, including \eqref{eq:reduced-transmission}; the separated
parts on these compact sets have continuous smooth kernels.
We have
$\varphi_j C_{j,s}=r_+ B_{j,s}T_{L_*,s}e_{\Omega}+r_+ B_{j,s}K_{L_*,s}e_{\Omega}$.
By \eqref{eq:truncated-finite-estimate} the first term is
norm-continuous from $X$ to $\overline H^N(\R^n_+)$.
For the second, take $L_*\geq N$ and use the norm-continuous
maps $K_{L_*,s}:L^2(M)\to H^{L_*}(M)$ and
$B_{j,s}:H^{L_*}(M)\to H^{L_*}(\R^n)$ before restriction.

To estimate $(1-\varphi_j)C_{j,s}$, note that the convolution kernel
$k_s$ of $\Lambda_{+,\mathrm{flat}}^s$ is evaluated at a positive
distance from the origin. Integration by parts in frequency gives
\[
 |\partial_z^\beta\partial_s^\ell k_s(z)|
 \leq C_{\varepsilon,J,\beta,B}\langle z\rangle^{-B},
 \qquad |z|\geq\varepsilon,\quad |\beta|\leq N,\quad \ell=0,1,
\]
for any fixed $B>0$; the logarithm in the differentiated
symbol is absorbed by taking more frequency derivatives.
For $B>n/2$, the resulting kernel derivatives are square integrable in
$(x,y)$, with $x\in\R^n$ and $y$ in the fixed compact support of the
cutoff. Thus
$(1-\varphi_j)\Lambda_{+,\mathrm{flat}}^s Z_j$ is uniformly bounded
and norm-continuous from $L^2(M)$ to $H^N(\R^n)$.
The factorization $R_s=R^0_{s,\zeta}C_s$ gives norm continuity
of $R_s$ on $L^2(M)$: the negative order of $R^0_{s,\zeta}$
absorbs its parameter logarithm since $s\geq s_0>0$.
After composition with $R_se_{\Omega}$ and restriction to the half-space,
this gives the estimate for $(1-\varphi_j)C_{j,s}$. Combining it with
the estimate for $\varphi_j C_{j,s}$ proves uniform boundedness and
norm continuity of $C_{j,s}$ from $X$ to $\overline H^N(\R^n_+)$.

\smallskip\noindent\emph{The normal multiplier and its boundary traces.}
The comparison in \cite[Lemma 1.2]{Grubb} is based on
one-dimensional multipliers in the normal variable. We give the
finite estimates that make this comparison uniform in $s$ and
control its parameter differences.
Use the classical flat symbol from \cite[equation (1.14)]{Grubb},
written on the positive side as
\[
 \lambda_+(\xi',\xi_n)
 =\ell(\xi')\vartheta\!\left(\frac{\xi_n}{\kappa\ell(\xi')}\right)
      +i\xi_n.
\]
Here $\ell$ is a fixed positive smooth version of $|\xi'|$, equal
to $|\xi'|$ outside a ball and comparable to $\langle\xi'\rangle$.
The fixed function $\vartheta$ is a Schwartz function with
$\vartheta(0)=1$ whose inverse Fourier transform is supported
in $[0,\infty)$. It is the conjugate of the auxiliary function
for Grubb's negative-side symbol in \cite[equation (1.14)]{Grubb},
whose inverse Fourier transform is supported in the negative
half-line. The fixed constant $\kappa$ is chosen as in that
construction so that $\lambda_+$ is nonvanishing and its powers
are positive-side symbols. Thus
$\Lambda_{+,\mathrm{flat}}^s=\Op(\lambda_+^s)$.
With the compatible logarithm branches, the symbol of $Y_s$ is
\[
 \rho(\xi',\xi_n)^s,\qquad
 \rho(\xi',\xi_n)
 =\frac{\langle\xi'\rangle+i\xi_n}{\lambda_+(\xi',\xi_n)}.
\]
Both factors preserve support in the closed positive half-space.
The analytic nonvanishing in the lower half-plane follows from
\cite[equations (1.14)--(1.16), Lemma 1.2]{Grubb} for the
classical plus symbol and from $\Re(a+i\xi_n)>0$ there for $a>0$.
On the real axis the ratio $\rho$ has a compatible continuous
logarithm satisfying $\sup_{\xi',\xi_n}|\log\rho|<\infty$:
the comparison with Grubb's $[\xi']+i\xi_n$ has bounded
logarithm since $[\xi']/\langle\xi'\rangle$ is in a compact
positive interval, and the other factor is uniformly close to
$1$ by \cite[equation (1.16)]{Grubb}. The analytic condition gives
positive-side support; the real-axis bound gives uniform parameter
derivatives. 

Put $a=\langle\xi'\rangle$,
$\mathfrak c=\ell(\xi')/a\in[c_-,c_+]\Subset(0,\infty)$, and
$h_{s,\xi'}(\tau)=\rho(\xi',a\tau)^s$. Then
\[
 h_{s,\xi'}(\tau)
 =\left(\frac{1+i\tau}
 {i\tau+\mathfrak c\vartheta(\tau/(\kappa\mathfrak c))}\right)^s.
\]
The function $\mathfrak c\vartheta(\tau/(\kappa\mathfrak c))$
and all its $\tau$ derivatives decay faster than any power,
uniformly in $\mathfrak c$.
For large $|\tau|$, setting $z=(1+i\tau)^{-1}$ expresses the
last formula as
$(1-z+\mathfrak c\vartheta(\tau/(\kappa\mathfrak c))z)^{-s}$.
Taylor expansion at $z=0$ therefore gives, for any fixed integer
$L\geq1$,
\[
 h_{s,\xi'}(\tau)
 =1+\sum_{j=1}^{L-1}d_j(s)(1+i\tau)^{-j}
       +\mathcal R_{L,s,\xi'}(\tau),
 \qquad
 d_j(s)=\frac{s(s+1)\cdots(s+j-1)}{j!}.
\]
For every prescribed finite $k$, the remainder satisfies
\begin{equation}\label{eq:comparison-remainder}
 \sup_{\substack{s\in J,\,\xi',\,\tau\\0\leq q\leq k}}
 \langle\tau\rangle^{L+q}
 \left(
 |\partial_\tau^q\mathcal R_{L,s,\xi'}(\tau)|
 +|\partial_\tau^q\partial_s\mathcal R_{L,s,\xi'}(\tau)|
 \right)\leq C_{J,L,k}.
\end{equation}
On bounded $\tau$ intervals this follows from nonvanishing of the
denominator and compactness of the parameters. Outside such an
interval it follows from the Taylor remainder and the rapid decay
just noted. The same rational powers occur at both ends of the
real axis, giving the one-dimensional type-zero transmission
relations. The coefficients $d_j$ and their derivatives are bounded
on $J$. Integrating the $s$ derivative also bounds each of these
finite seminorms for $h_{s,\xi'}-h_{t,\xi'}$ by $C|s-t|$.

We make the boundary terms in the Sobolev estimate explicit.
Choose $L>N+2$ and let
\[
 k_{s,\xi'}(r)=\frac1{2\pi}\int_\R
 e^{ir\tau}\mathcal R_{L,s,\xi'}(\tau)\dd\tau.
\]
This kernel is supported in $[0,\infty)$, since the remainder is
the difference of positive-side symbols. Plancherel's theorem
and the remainder estimates with $q=0,1$ give
\[
 \|k_{s,\xi'}\|_{L^1(\R)}
 +\sum_{j=0}^{N-1}\|\partial_r^j k_{s,\xi'}\|_{L^2(\R)}
 \leq C_{J,N}.
\]
For the $L^1$ bound, apply Cauchy--Schwarz with the weight
$(1+r^2)^{-1}$ and the $L^2$ bounds of
$\mathcal R_{L,s,\xi'}$ and its first $\tau$ derivative.
The identical estimates hold for $\partial_s k_{s,\xi'}$.
The convolution kernel of the multiplier $(1+i\tau)^{-j}$ is
$\mathbf1_{\{r>0\}}e^{-r}r^{j-1}/(j-1)!$. Consequently the kernel
$g_{s,\xi'}$ of the multiplier $h_{s,\xi'}-1$ satisfies
\[
 \|g_{s,\xi'}\|_{L^1(\R_+)}
 +\sum_{j=0}^{N-1}
   \|\partial_r^j g_{s,\xi'}\|_{L^2(\R_+)}
 \leq C_{J,N},
\]
and so does $\partial_s g_{s,\xi'}$. Derivatives in this display
are taken on the open half-line.

For a smooth compactly supported function $f$ on the closed
half-line, distributional differentiation gives
\[
 \partial_r^j(e_+f)=e_+f^{(j)}
 +\sum_{\ell=0}^{j-1}f^{(\ell)}(0)\delta_0^{(j-1-\ell)}.
\]
Convolving with $g_{s,\xi'}$ gives, for $r>0$ and $1\leq j\leq N$,
\[
 \partial_r^j\bigl(g_{s,\xi'}*e_+f\bigr)(r)
 =\bigl(g_{s,\xi'}*e_+f^{(j)}\bigr)(r)
 +\sum_{\ell=0}^{j-1}
 f^{(\ell)}(0)\,
 \partial_r^{j-1-\ell}g_{s,\xi'}(r).
\]
Young's inequality bounds the convolution term in $L^2$, and the
trace inequalities
$|f^{(\ell)}(0)|\leq C_N\|f\|_{H^N(\R_+)}$,
$0\leq\ell\leq N-1$, bound every term in the sum.
The case $j=0$ uses Young's inequality alone. Adding the identity
operator proves a uniform $H^N(\R_+)$ bound for the truncated
multiplier with symbol $h_{s,\xi'}$.
Applying the same argument to $\partial_s g_{s,\xi'}$ and
integrating between $t$ and $s$ gives a bound $C_{J,N}|s-t|$ for
the difference. Density extends both estimates to all of
$H^N(\R_+)$.

To return to the original normal variable, set
$\widetilde f(t)=f(t/a)$. The change of variables is exact:
\[
 \sum_{j=0}^N a^{2(N-j)}
       \|\partial_r^j f\|_{L^2(\R_+)}^2
 =a^{2N-1}\sum_{j=0}^N
       \|\partial_t^j\widetilde f\|_{L^2(\R_+)}^2.
\]
It conjugates the normal multiplier with symbol
$\rho(\xi',\xi_n)^s$ to the one with symbol $h_{s,\xi'}(\tau)$.
Here $\widehat v(\xi',r)$ denotes the unitary Fourier transform
in the tangential variables only. An equivalent squared norm on
$\overline H^N(\R^n_+)$ is
\[
 \sum_{j=0}^N\int_{\R^{n-1}}\langle\xi'\rangle^{2(N-j)}
 \|\partial_r^j\widehat v(\xi',\cdot)\|_{L^2(\R_+)}^2\dd\xi'.
\]
Integrating the uniform one-dimensional estimates in $\xi'$ gives
\begin{equation}\label{eq:equivalence-parameter}
 \sup_{s\in J}\|Y_{s,+}\|_{\overline H^N\to\overline H^N}\leq C_{J,N},
 \qquad
 \|Y_{s,+}-Y_{t,+}\|_{\overline H^N\to\overline H^N}
       \leq C_{J,N}|s-t|,
\end{equation}
where $Y_{s,+}=r_+Y_se_+$.
The argument keeps the tangential parameter in the normal multiplier
estimates. It does not treat $\Xi_+^s$ as a classical symbol in all
frequency variables.

\smallskip\noindent\emph{The quotient in boundary coordinates.}
Since $z_{j,s}(h)\in H^s(\R^n)$ is supported in the closed
half-space, both $\Lambda_{+,\mathrm{flat}}^s z_{j,s}(h)$ and
$\Xi_+^s z_{j,s}(h)$ belong to $L^2$ and have the same support
property. They are therefore the zero extensions of their
restrictions. Thus $T_{j,s}=Y_{s,+}C_{j,s}$, so $T_{j,s}$ is
uniformly bounded and norm-continuous. Inverting $\Xi_+^s$ and using
\eqref{eq:normal-kernel}, we obtain
\begin{equation}\label{eq:local-quotient-factorization}
 r^{-s}r_+z_{j,s}(h)=\mathcal B_s T_{j,s}h.
\end{equation}
Equations \eqref{eq:flat-quotient-continuity} and
\eqref{eq:local-quotient-factorization} imply
\[
 \|\mathcal B_sT_{j,s}-\mathcal B_tT_{j,t}\|_{X\to C^2}
 \leq C_J\bigl(|s-t|+\|T_{j,s}-T_{j,t}\|_{X\to\overline H^N}\bigr)
 \longrightarrow0.
\]

The interior cutoff is supported on $K$ where $\delta\geq c_K>0$.
Write this cutoff as $\chi_0$ and choose
$\widetilde\chi_0\in C_c^\infty(\Omega)$ equal to one near its support.
Take $k=\lfloor n/2\rfloor+3<N-2$ and $L_*\geq N$.
To estimate the finite part $\chi_0R^0_{s,\zeta}T_{L_*,s}e_{\Omega}$,
take $h\in X$ and write
\[
 e_{\Omega}h=\widetilde\chi_0e_{\Omega}h+(1-\widetilde\chi_0)e_{\Omega}h.
\]
For the first term, $\widetilde\chi_0e_{\Omega}:X\to H^N(M)$ is bounded.
Since $N-k>2$, the logarithmic factor from differentiation in $s$
is controlled in the estimate from $H^N(M)$ to $H^k(M)$, so the
finite product of order $-s$ is norm-continuous between these spaces.
For the second term, the supports of $\chi_0$ and $1-\widetilde\chi_0$
are separated, and the resulting kernel is smooth and depends
continuously on $s$. For the remainder $\chi_0R^0_{s,\zeta}K_{L_*,s}e_{\Omega}$,
the map $s\mapsto K_{L_*,s}$ is continuous in the operator norm
from $L^2(M)$ to $H^{L_*}(M)$. Since $L_*\ge N$, we may then apply
the same $H^N(M)$ to $H^k(M)$ estimate to $R^0_{s,\zeta}$.
Sobolev embedding into $C^2$ and multiplication by $\delta^{-s}$
on this fixed compact set now give the required interior estimate. Summing the finite partition of unity and
returning through the fixed charts proves
\eqref{eq:B-continuity}. Combining it with \eqref{eq:v-continuity}
proves continuity of $\psi_s=B_sh_s$ in $C^2(\overline{\Omega})$
for $s\in[s_0,1]$. At $s=1$ it gives $\psi_1=U_1/\delta$.
Repeating the fixed-order regularity argument at arbitrarily high
Sobolev order gives $\psi_s\in C^\infty(\overline{\Omega})$.

\medskip
\noindent\emph{Step 4: Positivity of the quotient.}
A bounded smooth domain has a uniform interior ball radius.
Choose a smaller radius $r_0>0$ if necessary so that $r_0$ is also
less than the width of the tubular neighborhood where $\delta$
equals the distance to the boundary.
At any boundary point $z$, compare with the ball of radius $r_0$
tangent at $z$. Let $\nu_{\mathrm{in}}(z)$ be the inward unit normal
to $\partial\Omega$ at $z$. At $z+r\nu_{\mathrm{in}}(z)$,
\eqref{eq:ball} gives
\[
 \psi_s(z+r\nu_{\mathrm{in}}(z))
 \geq\gamma_{n,s}(2r_0-r)^s,
 \quad 0<r<r_0.
\]
The coefficient $\gamma_{n,s}$ is positive and continuous on
$[s_0,1]$, with $\gamma_{n,1}=1/(2n)$. The comparison therefore
includes the classical endpoint. Taking the boundary limit gives a
positive bound, uniform for $s\in[s_0,1]$.
Positivity in the interior was proved in
\cref{sec:preliminaries}. Thus $\psi_s>0$ on $\overline{\Omega}$.
The continuous map $J\to C^2(\overline{\Omega})$ and compactness of
$J\times\overline{\Omega}$ give both bounds in
\eqref{eq:quotient-bounds}. Finally, on $K\Subset \Omega$, multiplication
by $\delta^s$ is continuous in $C^2$, proving the last assertion.
\end{proof}

\section*{Acknowledgements}
The second author is deeply grateful to Professor Xi-Nan Ma for his advice, constant support and encouragement. This work was supported by the Natural Science Foundation of Heilongjiang Province (Grant No. PL2025A006) and Program for Young Talents of Basic Research in University of Heilongjiang Province (Grant No. YQJH2025116). AI tools assisted with mathematical exploration and manuscript preparation. The authors take responsibility for the content of the manuscript, including all mathematical statements and proofs.

\printauthorinformation

\end{document}